\documentclass[11pt,reqno]{amsart}
\usepackage[T1]{fontenc}
\usepackage{lmodern,amsmath,amssymb,mathtools,booktabs}
\usepackage[expansion=false]{microtype}
\usepackage[unicode,hidelinks]{hyperref}
\hypersetup{pdfauthor={Xiangzhi Cao},pdftitle={Strict Nagata inequalities on very general complete intersection surfaces},pdfsubject={Algebraic geometry, local positivity},pdfkeywords={Seshadri constants, monomial valuations, finite covers, complete intersections}}
\allowdisplaybreaks[2]
\numberwithin{equation}{section}
\newtheorem{theorem}{Theorem}[section]
\newtheorem{proposition}[theorem]{Proposition}
\newtheorem{lemma}[theorem]{Lemma}
\newtheorem{corollary}[theorem]{Corollary}
\theoremstyle{definition}

\theoremstyle{remark}
\newtheorem{remark}[theorem]{Remark}
\newcommand{\PP}{\mathbb P}
\newcommand{\CC}{\mathbb C}
\newcommand{\OO}{\mathcal O}
\newcommand{\muH}{\widehat\mu}
\newcommand{\ord}{\operatorname{ord}}
\newcommand{\mult}{\operatorname{mult}}
\newcommand{\Nm}{\operatorname{N}}
\newcommand{\init}{\operatorname{in}}
\newcommand{\eps}{\varepsilon}

\newcommand{\NE}{\overline{\mathrm{NE}}}
\newcommand{\RR}{\mathbb R}
\newcommand{\str}{\mathcal S}
\newcommand{\Pic}{\operatorname{Pic}}
\newcommand{\Z}{\mathbb Z}
\newcommand{\QQ}{\mathbb Q}

\title[Strict Nagata inequalities on complete intersections]{Strict Nagata inequalities on very general complete intersection surfaces}
\author{Xiangzhi Cao}
\thanks{Xiangzhi Cao, Nanjing Xiaozhuang University, China. \texttt{aaa7756kijlp@163.com}.}
\begin{document}
\begin{abstract}
Let $H$ be the hyperplane class on a smooth complete intersection
surface $X$ of general type or K3 type, and set $D=H^2$.
At $r$ very general points we prove that every integral curve has
degree strictly greater than $\sqrt{\frac{D}{r}}$ times the sum of its
multiplicities. For very general $X$ this holds for every $r\ge1$
except at one point on a quartic, where the tangent section
attains the bound. In particular the one-point constants on
the K3 surfaces of degrees six and eight are $\sqrt6$ and
$\sqrt8$. For an arbitrary
smooth member it holds for $r\ge D$. The coefficient is optimal.
To treat a fixed surface we study sections along a degeneration
of a nodal hyperplane section and use a separate first-order
argument at the critical slope. A triple cover of a singular double
plane gives the K3 case of degree six. For degree eight we lift jets
of a double plane through a family of three quadrics in
characteristic two and transfer the resulting minors to
characteristic zero. Successive collisions give sharp
inequalities for unequal weights. We also determine when the nef
cone of the blow-up of a very general member is polyhedral and
construct families of non-exposed extremal rays of its cone of curves.
\end{abstract}
\maketitle

\section{Introduction}

The multipoint Seshadri constant measures degree relative to
multiplicity. When does a curve attain the infimum?
On a very general quartic surface a tangent plane section does so
at one point. On a very general sextic every integral curve
has degree strictly larger than the sum of its multiplicities at
six very general points, although the optimal coefficient is one.

We work over $\CC$ unless another field is specified. For an ample line bundle $H$ on a
smooth projective surface $X$ and distinct points $p_1,\ldots,p_r$,
write
\[
 \eps(H;p_1,\ldots,p_r)=
 \inf_C\frac{H\cdot C}{\sum_i\mult_{p_i}C}
 \le \sqrt{\frac{H^2}{r}},
\]
where $C$ ranges over integral curves meeting the configuration.
On the blow-up $\pi:Y\to X$ with exceptional curves $E_i$, this
number is the largest $a$ for which $\pi^*H-a\sum_i E_i$ is nef.
Squaring gives the upper bound. We denote the value at a very
general ordered tuple by $\eps(H;r)$. A divisor is strictly nef
if it has positive intersection with every integral curve.

\subsection*{The results}
A very general choice means a choice outside a countable union of
proper closed subsets. For the statements in which the surface
varies, one may choose it once for all the indicated numbers of points.

\begin{theorem}[Very general surfaces]\label{main}
Let $X\subset\PP^{c+2}$ be a very general smooth complete intersection
surface of multidegree $(d_1,\ldots,d_c)$, where $d_i\ge2$. Put
$H=\OO_X(1)$ and $D=\prod_i d_i$. Assume $K_X$ is nef and $r\ge1$.
If $X$ is a quartic, assume $r\ge2$.
For very general $p_1,\ldots,p_r\in X$ and every integral curve $C\subset X$,
\begin{equation}\label{ineq}
 H\cdot C>\sqrt{\frac{D}{r}}\sum_{i=1}^r\mult_{p_i} C.
\end{equation}
Consequently $\eps(H;r)=\sqrt{\frac{D}{r}}$, and
$\pi^*H-\sqrt{\frac{D}{r}}\sum_i E_i$ is strictly nef of square zero.
\end{theorem}

By adjunction $K_X=(\sum_i(d_i-1)-3)H$. Thus we treat
complete intersections of general type and all three K3 types
$(4),(2,3),(2,2,2)$. In particular, at a very general point,
\[
  \eps(\OO_{X_{2,3}}(1);1)=\sqrt6,\qquad
  \eps(\OO_{X_{2,2,2}}(1);1)=\sqrt8 .
\]
The marked point matters. The global Seshadri constants studied
by Galati and Knutsen \cite{GK} take the infimum over the point
as well. Here the point is very general on a very general member.

\begin{corollary}\label{hyp}
For a very general smooth surface $X_d\subset\PP^3$ of degree $d\ge4$,
\[
 \eps(\OO_{X_d}(1);r)=\sqrt{\frac dr}\qquad(r\ge1).
\]
A curve computes the constant exactly when $(d,r)=(4,1)$.
\end{corollary}

In particular the one-point values in degrees five and seven are $\sqrt5$
and $\sqrt7$, and the two-point value in degree four is $\sqrt2$.

We now fix the surface. The following statement includes surfaces
with extra divisor classes. No Picard number assumption is made.

\begin{theorem}[Fixed surfaces]\label{fixedintro}
Let $X$ be any smooth complete intersection surface of general type
or K3 type, of degree $D$. Then \eqref{ineq} holds at $r$ very
general points for every $r\ge D$. In particular
$\eps(H;r)=\sqrt{\frac{D}{r}}$ and no curve computes it.
\end{theorem}

For instance the four-point assertion holds on every smooth quartic,
including quartics containing lines. The proof treats all line bundles
on the fixed surface. It gives more information on the weighted
orders of a local equation of any effective divisor.

\subsection*{Relation to earlier work}
For background on local positivity see \cite{Primer}.
Ito's bound \cite[Theorem~4.9]{Ito} for hypersurfaces gives
$\lfloor\sqrt{\frac{d}{r}}\rfloor\le\eps(H;r)$. The proof of the plane
Nagata conjecture \cite{OpenAINagata} led to new methods for the
multipoint problem. Tevelev \cite{Tevelev} studied the valuative
form proposed in \cite{DHKRS}. Building on \cite{KR}, Rollenske
\cite[Theorems~A--C]{Rollenske} obtained maximal one-point constants
for very general hypersurfaces of degrees $4,6,8,9$ and $d\ge10$.
The earlier preprint \cite{Cao} established the
formula in Corollary~\ref{hyp}. Here we address attainment and
extend the result to complete intersections.

Bruce \cite[Theorem~A]{Bruce} and Ito \cite[Theorem~7.2]{ItoNew}
prove maximality for $r\ge D$ in the presence of an appropriate
nodal hyperplane section. Ito also obtains a volume equality for
weighted jets \cite[Theorem~C.4]{ItoNew} and strict nefness for
the plane above slope nine \cite[Corollary~C.7]{ItoNew}.
Matsumoto \cite{Matsumoto} gives an elementary treatment of the
plane inequality in arbitrary characteristic. See \cite{LU} for
eventual maximality and applications to nef cones.
On our fixed surfaces the nodal section exists by
Lemma~\ref{nodal:tangent}. Thus the additional issue in
Theorem~\ref{fixedintro} is equality on an individual curve.
If $Dr$ is not a square, irrationality already rules out such a
curve once maximality is known. The case of a square requires a
finite-degree argument.

\subsection*{Valuations and unequal weights}
At a smooth point with formal parameters $(u,v)$ let $\nu_{a,b}$
denote the least $ai+bj$ of a monomial $u^iv^j$ occurring in a local
equation or section. Both weights are positive. Write $\nu_i$ for
$\nu_{1,t_i}$ at $p_i$, and put $T=\sum_i t_i$. For example
$\nu_{1,1}$ is ordinary order. We specify parameters by excluding
countably many closed conditions on finite jets.

\begin{theorem}\label{real}
Let $X$ be as in Theorem~\ref{fixedintro}. At very general points
with very general parameters, simultaneously for all $t_i>0$
with $T\ge D$ and every nonzero effective divisor $G$, one has
\begin{equation}\label{sumdiv}
 \sum_i\nu_i(G)<\sqrt{\frac{T}{D}}\,H\cdot G .
\end{equation}
If $X$ is very general and its equations include one of degree at
least six, two cubics, three quadrics, or a quartic and another
equation, then \eqref{sumdiv} holds for every $T>0$. On a very
general quartic it holds for every $T>0$ other than $T=1$.
In all these ranges
\begin{equation}\label{sum}
 \sum_i\nu_i(s)<k\sqrt{DT}
 \qquad (k\ge1,\quad 0\ne s\in H^0(X,kH)),
\end{equation}
and the supremum of $k^{-1}\sum_i\nu_i(s)$ is $\sqrt{DT}$.
\end{theorem}

There is a useful way to vary both weights. Cut a rectangle by
a segment parallel to one side joining opposite sides, and repeat
on the resulting pieces. Proposition~\ref{collision} transfers a
strict estimate from the original rectangle to all final pieces,
with the side lengths as the two weights. If the pieces are squares
of sides $\lambda_i$, their valuations are $\lambda_i\ord_{p_i}$.
For instance, a $2$ by $4$ rectangle gives, on every very general
surface of Theorem~\ref{main},
\[
 H\cdot C>\sqrt{\frac D8}\left(2\mult_{p_1}C+
          \sum_{i=2}^5\mult_{p_i}C\right).
\]
The associated class on the blow-up has square zero, so the
coefficient cannot be increased.

\begin{theorem}[Cones of blow-ups]\label{conesintro}
Let $Y$ be the blow-up of a very general surface as in
Theorem~\ref{main} at $r$ very general points. Its nef cone is
polyhedral over $\RR$ exactly for $r\le1$. For $r\ge5$ the closed
cone of curves has at least $\frac{r!}{4}$ non-exposed extremal
rays. It has a continuum of such rays for $r\ge11$.
\end{theorem}

\subsection*{Proof strategy}
The proofs separate three ranges of the slope $t$. Above $D$ we
follow the degeneration to a cycle of curves in \cite{Bruce}.
A one-sided perturbation of the slope of a lattice diagram gives
a half-open interval in each row count. This excludes a section
even when its predicted order is integral. At $D$ a unique section
survives on a special jet. A first-order variation removes it.
For $t<D$ we construct finite maps with prescribed initial terms,
or project a del Pezzo surface and test whether the only possible
section descends. In degree six, a singular branch divisor makes
a cubic root compatible with a quadric equation
(Proposition~\ref{sixnew}). In degree eight we use the binomial
form of the row calculation (Remark~\ref{hasse}) and recover the
sections lost by the map to the Veronese surface
(Proposition~\ref{eightnew}). Corollary~\ref{extraranges} enlarges
two intervals of nonintegral slopes by prescribing the branch
curve in the nodal degeneration. Section~\ref{sec:collision} passes to distinct
points. Section~\ref{cones} determines the faces and proves
Theorem~\ref{conesintro}.

For the fixed-surface result one can go directly from
Theorem~\ref{nodal} and Theorem~\ref{fixed:endpoint} to
Proposition~\ref{collision} and the proof of
Theorem~\ref{fixedintro}. The covering constructions are needed for
the smaller numbers of points on a varying surface.

\section{Valuations, finite morphisms and jets}\label{sec:valuations}
For an integral projective surface $S$, a line bundle $H$ and a real valuation $\nu$ of $\CC(S)$ centered at a closed point $P$, set
\[
 \muH_H(\nu)=\sup_{k\geq1}\left\{
 \frac{\nu(F)}{k}:0\neq F\in H^0(S,H^{\otimes k})\right\}.
\]
The value of a section is computed with a local trivialization at the center and is independent of this choice. An empty space of nonzero sections contributes nothing to the supremum. The definition immediately gives the uniform bound $\nu(F)\leq k\muH_H(\nu)$. Taking powers of sections shows that $\muH_{H^{\otimes c}}(\nu)=c\muH_H(\nu)$ for every positive integer $c$. The invariant is homogeneous in the valuation as well.

If $P$ is smooth, $(x,y)$ is a regular system of parameters, and $p,q>0$, the monomial valuation $\nu_{p,q}$ in these parameters is specified by
\[
 \nu_{p,q}\left(\sum_{i,j\geq0}a_{ij}x^iy^j\right)
     =\min_{a_{ij}\neq0}(pi+qj).
\]
Here the expression is taken in the completed local ring, identified with $\CC[[x,y]]$. When $H$ is ample, comparison of the number of monomials of value less than $M$ with the asymptotic Riemann--Roch formula gives
\begin{equation}\label{eq:minlower}
 \muH_H(\nu_{p,q})\geq\sqrt{pqH^2}.
\end{equation}
Indeed, the colength of the valuation ideal $\{\nu_{p,q}\geq M\}$ is $\frac{M^2}{2pq}+O(M)$, whereas $h^0(S,H^{\otimes k})=\frac{k^2H^2}{2}+O(k)$. We call $\nu_{p,q}$ \emph{minimal} for $H$ if equality holds in \eqref{eq:minlower}.

\begin{proposition}[Norm transfer]\label{prop:norm}
Let $f:X\to S$ be a finite surjective morphism of integral projective varieties over $\CC$, with $S$ normal. Let $H$ be an ample line bundle on $S$. Suppose a real valuation $\nu$ of $\CC(S)$ centered at a closed point has exactly one extension $w$ to $\CC(X)$, normalized by $w|_{\CC(S)}=\nu$. Then
\begin{equation}\label{eq:transfer}
                  \muH_{f^*H}(w)=\muH_H(\nu).
\end{equation}
\end{proposition}
\begin{proof}
Write $K=\CC(S)$, $M=\CC(X)$ and $n=[M:K]$. Extend $\nu$ to a normal closure of $M/K$. Since $M/K$ is separable and the extension of $\nu$ to $M$ is unique, each of the $n$ conjugates of an element $g\in M^*$ has the same value $w(g)$. Thus
\begin{equation}\label{eq:norm}
                 \nu(\Nm_{M/K}(g))=nw(g).
\end{equation}
For $0\neq s\in H^0(X,f^*H^{\otimes k})$, the field norm, applied to the local functions representing $s$, defines a section $\Nm_f(s)$ of $H^{\otimes nk}$. To see regularity, trivialize $H$ on an affine normal open set $\operatorname{Spec}A\subset S$. The function representing $s$ belongs to the finite $A$-algebra of the inverse image, so its field norm is integral over $A$ and lies in $K$. Since $A$ is integrally closed, the norm belongs to $A$. The transformation rule for norms under change of trivialization is the $n$th power of that for the original section. In particular, the local norms glue to the stated global section, which is nonzero.

Using local trivializations at the centers in \eqref{eq:norm} yields
\[
 nw(s)=\nu(\Nm_f(s))\leq nk\muH_H(\nu).
\]
Taking the supremum proves one inequality in \eqref{eq:transfer}. The other follows by pulling back nonzero sections of powers of $H$.
\end{proof}

The following criterion makes the uniqueness hypothesis verifiable by local computations.

\begin{lemma}[Monomial initial terms]\label{lem:monomial}
Let $f:X\to S$ be as in Proposition~\ref{prop:norm}, now with $X$ and $S$ surfaces. Let $Q\in X$ and $P=f(Q)\in S$ be smooth points, with regular parameters $(u,v)$ and $(x,y)$, respectively. Let $w$ be monomial of relatively prime positive integral weights $(\alpha,\beta)$ in $(u,v)$. Suppose
\begin{equation}\label{eq:initial}
 \init_w(f^*x)=c_1u^a,\qquad
 \init_w(f^*y)=c_2v^b,
 \qquad ab=\deg f,
\end{equation}
where $a,b$ are positive integers and $c_1,c_2\in\CC^*$. Then $w$ restricts to the monomial valuation $\nu_{a\alpha,b\beta}$ in $(x,y)$, and it is the unique extension of this restriction. In particular,
\begin{equation}\label{eq:mintransfer}
 \muH_{f^*H}(w)=\muH_H(\nu_{a\alpha,b\beta}).
\end{equation}
Moreover, $w$ is minimal for $f^*H$ if and only if $\nu_{a\alpha,b\beta}$ is minimal for $H$.
\end{lemma}
\begin{proof}
Distinct monomials $x^iy^j$ have distinct pullback initial monomials, by \eqref{eq:initial}. Hence there is no cancellation among the initial terms of least weight, which proves the restriction assertion. Put $g=\gcd(a\alpha,b\beta)$ and denote the restriction by $\nu$. The value groups of $w$ and $\nu$ are $\mathbb Z$ and $g\mathbb Z$, respectively, and the ramification index is $e=g$.

For a monomial valuation of two positive integral weights at a smooth point, the residue field is generated by the residue of a weight-zero ratio of the two parameters with primitive exponent vector. This follows by writing a value-zero rational function as a quotient of its two homogeneous initial forms. Thus, writing bars for residue classes, we have
\[
 \kappa(w)=\CC(T),\quad T=\overline{\frac{u^\beta}{v^\alpha}},
 \qquad
 \kappa(\nu)=\CC(R),\quad R=\overline{\frac{x^{b\beta g^{-1}}}{y^{a\alpha g^{-1}}}}.
\]
By \eqref{eq:initial}, the embedding of residue fields is $R\mapsto cT^{\frac{ab}{g}}$ for some $c\in\CC^*$. The integer $g$ divides $ab$ because it divides both $ab\alpha$ and $ab\beta$. Hence the residue degree is $\frac{ab}{g}$. The product of ramification index and residue degree is $ab=[\CC(X):\CC(S)]$. The fundamental inequality for extensions of valuations (see, for example, \cite{EnglerPrestel}) now excludes every other extension. Proposition~\ref{prop:norm} proves \eqref{eq:mintransfer}.

Finally, $(f^*H)^2=abH^2$ by the projection formula, and consequently the lower bounds in \eqref{eq:minlower} for the two sides of \eqref{eq:mintransfer} coincide. This proves the last assertion.
\end{proof}

\begin{remark}
Rollenske's cyclic-cover norm argument \cite[Proposition~3.2]{Rollenske} is a special case of Proposition~\ref{prop:norm}. The more general finite-cover and weight choices are suggested in \cite[Remark~6.4]{Rollenske}. Lemma~\ref{lem:monomial} only requires information about the initial terms of the morphism.
\end{remark}

\subsection{Strict bounds and jets}
For $t\in\QQ$, $t\ge1$, write $t\in\str(S,H)$ if, at a very general
smooth point with very general parameters, one has
\begin{equation}\label{strict}
 \nu_{1,t}(s)<k\sqrt{tH^2}
 \qquad(k\ge1,\quad 0\ne s\in H^0(S,kH)).
\end{equation}
For a family we use this notation on its very general member.
For complete intersections we abbreviate it to
$\str(d_1,\ldots,d_c)$. All intervals in statements about $\str$
are intersected with $\QQ$. Replacing $H$ by a positive multiple
preserves \eqref{strict}, since one can take powers of sections.
The inequality is stronger than minimality only when the bound can be attained.
By \eqref{eq:norm}, a strict bound on the base gives a strict bound
upstairs in Lemma~\ref{lem:monomial} since the norm of a nonzero section
is nonzero. For rational weights we clear denominators before applying
that lemma.

For an integer $\ell\geq2$, a length-$\ell$ curvilinear subscheme supported at a smooth point of a surface has local ideal $(x^\ell,y-\phi(x))$, in suitable parameters, with $\phi$ a polynomial modulo $x^\ell$. The parameter space of such schemes in the smooth locus of an integral surface is irreducible. Indeed, the support and tangent direction vary in an irreducible projectivized tangent bundle, and the remaining coefficients give affine-space charts over it. We use the following observation also for rational weight ratios.

\begin{lemma}\label{lem:jet}
Let $p,q$ be positive integers with $q\geq p$, and let $\ell=\lceil \frac{q}{p}\rceil$. If $\ell\geq2$, the monomial valuation of weights $(p,q)$ in parameters $(x,y)$ is determined by the curvilinear scheme $(x^\ell,y)$. If a smooth curve contains this scheme and has local defining equation $F$ with $F_y(P)\neq0$, then $(x,F)$ defines the same valuation.
\end{lemma}
\begin{proof}
Writing the equation of the curve as a unit times $y-\psi(x)$ gives $\ord_x\psi\geq\ell$. Since $p\ell\geq q$, the substitution $y\mapsto y-\psi(x)$ and its inverse preserve the filtration by weighted monomial ideals. Multiplication of the transverse parameter by a unit also preserves it. More generally, any change between parameter systems defining the same curvilinear scheme preserves the filtration because the new first parameter has value at least $p$, and the new second parameter belongs to $(y,x^\ell)$, so has value at least $q$. The same holds for the inverse change. Thus the two filtrations, and hence the valuations, coincide.
\end{proof}

For fixed $p,q,K$, the ideals of weight at least $K$ vary algebraically with the curvilinear jet. This can be seen in the above charts by substituting the truncated polynomial $\phi$ in the finite-dimensional space of ordinary jets of sufficiently high order. The resulting quotients have constant dimension, so the vanishing of a fixed space of sections with prescribed weighted order at least $K$ is an open condition. We will repeatedly intersect countably many such open conditions with a nonempty open condition on the curvilinear jet.

For $t=1$ only the center matters. For $t=\frac{q}{p}>1$ we use jets
of length $\lceil t\rceil$ as in Lemma~\ref{lem:jet}.
In particular a general change of the low-weight parameter transverse
to the fixed high-weight parameter leaves the valuation unchanged.
If parameters are given analytically or formally, they can be replaced
by algebraic local parameters with the same sufficiently high jet.
Indeed, taking the truncation order larger than the ratio of the
larger weight to the smaller one preserves both the filtration and
the initial forms of the parameters. We use this observation when
applying Lemma~\ref{lem:monomial} to jets obtained by interpolation.

\begin{lemma}[Specialization]\label{spec}
Fix a multidegree and a rational slope $t\ge1$. To prove that $t$
belongs to $\str$ for this multidegree, it suffices, for each $k\ge1$,
to exhibit an integral complete intersection of that type with a smooth
marked point and parameters satisfying \eqref{strict} in degree $k$.
It also suffices to check the bound after pullback by a birational
morphism that is an isomorphism near the marked point.
\end{lemma}
\begin{proof}
Use the open subset of the product of the spaces of equations where
the equations form a regular sequence with integral intersection.
The family is flat and the Koszul resolution gives constant
$h^0(\OO_X(k))$ and surjectivity of the restriction of degree-$k$
forms. The relative smooth locus and the space of curvilinear jets
over it are smooth over the parameter space, with irreducible general
fiber. They are irreducible, since every component dominates the base
by openness and the total spaces are smooth.
Writing $t=\frac{q}{p}$, the required condition is injectivity of evaluation
modulo the ideal
\[
 \{\nu_{p,q}\ge \lceil k\sqrt{Dpq}\rceil\}.
\]
It is open by the jet description above. Its image is open, and over
each member of the image the condition holds on a nonempty open set
of jets. Intersect over $k$. The last assertion follows from injectivity
of pullback on sections and identification of the two local rings.
\end{proof}

The same argument applies to the weighted hypersurface families below.
They avoid the singular strata of the ambient space in the models used
here, and the graded hypersurface rings compute the spaces of sections
by the hypersurface exact sequence and the vanishing of intermediate
cohomology on weighted projective space. Equivalently, their affine
cones are Cohen--Macaulay of dimension three.

\begin{lemma}[Transfer of a jet minor]\label{intminor}
Fix a multidegree and a finite-colength monomial ideal in two
parameters. Let $h$ be the degree-$k$ Hilbert function of a complete
intersection surface of this multidegree. Over any field, suppose
a tuple of equations of the specified degrees has a marked zero with
Jacobian of full rank. If $h$ degree-$k$ forms have independent images
modulo the ideal in some formal parameters there, the corresponding
jet evaluation on a very general smooth complex member at very general
parameters is injective.
\end{lemma}
\begin{proof}
Work in the affine chart of the marked point and translate the
point to zero. The ambient equations now have zero constant terms.
Choose two free variables and a nonvanishing Jacobian minor in the
other variables. With the remaining coefficients indeterminate,
solve for these other variables successively in each homogeneous
degree. The coefficients belong to a polynomial ring over $\Z$
localized at the Jacobian minor. Indeed, at each step one inverts
the same linear system. Parameter changes to the required finite
order introduce only the inverse of their linear determinant.
We can take the columns to be all ambient degree-$k$ monomials,
since independence of $h$ linear combinations implies a nonzero
minor of size $h$. A minor nonzero after a field specialization
has nonzero numerator over $\Z$, hence also over $\CC$.
The chart of equations through the origin with this minor of the
Jacobian invertible is irreducible. Smooth complete intersections
are dense in it, by varying coordinates on a smooth pointed member.
Allowing the marked point to vary gives the same open condition by
translation. The Hilbert function and restriction of ambient forms
on the smooth locus are as in Lemma~\ref{spec}. In particular we
need no global smoothness assumption on the special tuple.
\end{proof}

\begin{lemma}[Real slopes]\label{continuity}
If \eqref{strict} holds for all rational slopes in an open interval,
it holds for all real slopes in that interval for a common very general
choice of formal parameters.
\end{lemma}
\begin{proof}
First choose a very general center in the projections of the
countably many dense open sets of admissible jets. Each projection
is open since the jet spaces are smooth over the smooth locus.
At this center choose a compatible system of parameters in all the
resulting dense opens. For example, in a local chart take the
coefficients of the two formal parameters, starting with their linear
parts, algebraically independent over a countable field containing
the center coordinates and the coefficients defining the excluded loci.
For a fixed nonzero section the weighted order is locally the minimum
of finitely many functions $i+jt$ with $i,j\in\Z_{\ge0}$. The weak
inequality follows by continuity. At an irrational slope the minimizing
pair is unique, so the weighted order is affine in a neighborhood.
Equality at its midpoint would contradict strict concavity of
$k\sqrt{H^2t}$ and the weak inequality at the two endpoints.
The lower bound \eqref{eq:minlower} gives minimality.
\end{proof}

\section{A fixed surface above the critical slope}\label{sec:nodal}

We use the degeneration of a nodal member of a linear system as in
Bruce \cite[Sections~3, 5 and 6]{Bruce}. The point here is to keep
the boundary of the lattice diagram. We first fix the line bundle
whose sections are to be tested. A small one-sided change of shear
then puts the relevant lattice heights in half-open intervals at the
limiting shear. This order of choices permits a strict bound, even
when its right hand side is an integer. Compare the finite-degree estimates in
\cite[Appendix~B and Corollary~C.7]{ItoNew} for the plane.

\begin{theorem}[A nodal member]\label{nodal}
Let $X$ be an integral projective surface, let $H$ be ample and put
$D=H^2$. Suppose $|H|$ contains an integral curve in the smooth locus of $X$ whose only
singularity is an ordinary node, and that the node is not a base
point of $|H|$. Fix a line bundle $M$ with $n=H\cdot M>0$.
At a very general point in very general formal parameters we have
\begin{equation}\label{nodal:bound}
 \nu_{1,t}(f)<n\sqrt{\frac{t}{D}}
 \qquad (t>D,\quad 0\ne f\in H^0(X,M)).
\end{equation}
If $X$ is smooth and $h^1(X,\OO_X)=0$, the same choice works for every such $M$.
\end{theorem}

\subsection{Counting rows at the limiting shear}

\begin{lemma}\label{nodal:rows}
Fix $t>D$, put $h=\frac{n}{D}$, $K=n\sqrt{\frac{t}{D}}$ and
$\alpha_0=\sqrt{Dt}-D$. Fix an integer $m$. For every positive
$\alpha$ sufficiently close to $\alpha_0$ from below, put
$\psi=h(\alpha-m)$ and consider
\[
 S_\alpha=\{(j,k)\in\Z^2: 0\le j\le h,\quad
       \psi-\alpha j\le k\le\psi+n-(\alpha+D)j\}.
\]
Every nonzero Laurent polynomial supported on $S_\alpha$ in
monomials $U^jv^k$ has order strictly below $K$ in parameters
$(v-1,U-1)$ of weights $(1,t)$ at $(1,1)$.
\end{lemma}
\begin{proof}
For an integer $\ell\ge0$ let $R_\ell$ be the set of heights $k$
whose row contains at least $\ell+1$ lattice points. At height $k$
the real interval for $j$ is given by
\[
 \max\left\{0,\frac{\psi-k}{\alpha}\right\}
 \le j\le \frac{\psi+n-k}{\alpha+D}.
\]
Its length, when nonempty, is at most $\frac{n}{\alpha+D}<h$, so $R_\ell$
is empty for $\ell\ge h$. For $0\le\ell<h$, a row in $R_\ell$ must
have length at least $\ell$. Comparing the upper endpoint with
each of the two lower bounds gives
\[
 A_\ell(\alpha):=-hm+\frac{\ell\alpha(\alpha+D)}{D}
 \ \le k\le\
 -hm+(h-\ell)(\alpha+D)=:B_\ell(\alpha).
\]
For $\alpha<\alpha_0$ the right endpoint is strictly smaller than
$B_\ell(\alpha_0)$. The left endpoint can be made so close to its
limit that no integer below $A_\ell(\alpha_0)$ lies between the two
left endpoints. There are only finitely many $\ell$ to consider.
Thus, simultaneously,
\[
 R_\ell\subset [A_\ell(\alpha_0),B_\ell(\alpha_0))\cap\Z,\qquad
 \#R_\ell\le\max\{0,\lceil K-t\ell\rceil\},
\]
since $B_\ell(\alpha_0)-A_\ell(\alpha_0)=K-t\ell$.

Suppose $\sum c_{jk}U^jv^k$ has order at least $K$. Applying
$(U\partial_U)^\ell(v\partial_v)^b$ at $(1,1)$ gives
\[
 \sum_k k^b\sum_j j^\ell c_{jk}=0
 \qquad(b\in\Z_{\ge0},\quad b+t\ell<K).
\]
Induct on $\ell$. At the start of step $\ell$, rows of size at
most $\ell$ have already vanished. There are at least $\#R_\ell$
equations in the remaining row moments. The Vandermonde matrix in
the distinct heights $k$ shows that each moment
$\sum_j j^\ell c_{jk}$ vanishes. On any row of size $\ell+1$ the
moments of orders $0,\ldots,\ell$ now vanish. A second Vandermonde
matrix, this time in $j$, kills the row. This proves the assertion.
\end{proof}

\begin{remark}[Why the perturbation matters]\label{boundaryexample}
Take $D=4$, $n=12$ and $t=9$. Then $h=3$, $K=18$ and we may
take $m=\alpha_0=2$. The table lists the possible integers $k$
in each column. Here $0<\eta<\frac13$.
\[
\begin{array}{c|cccc}
 & j=0 & j=1 & j=2 & j=3\\ \hline
 \alpha=2       &[0,12]&[-2,6]&[-4,0]&\{-6\}\\
 \alpha=2-\eta  &[0,11]&[-2,5]&[-4,-1]&\{-6\}
\end{array}
\]
At the limiting shear the row $k=0$ contains three points, whereas
$K-2t=0$ allows no such row. In fact the diagram has $28$ monomials
and the jet space has dimension only $18+9=27$. The perturbation
removes the third point from that row. In the geometric argument
the choice of shear may depend on the line bundle being tested.
\end{remark}

\subsection{Specializing the coefficients}

\begin{proof}[Proof of Theorem~\ref{nodal}]
Fix $t>D$ and $M$. Choose $m=\lceil\alpha_0\rceil$ and then
a rational $\alpha<\alpha_0$ as in Lemma~\ref{nodal:rows}, so
close that $0<m-\alpha<D$. Write
\[
 w=\frac{m-\alpha}{D}=\frac ae,\qquad
 0<a<e,\qquad e\ge3.
\]
One may multiply $a,e$ by a common integer. Set $R=\CC[[s]]$,
$L=\CC((s))$.

\smallskip\noindent\emph{The cycle of components.}
Smooth the nodal curve in a pencil of $|H|$ whose second generator
misses the node, and make the base change from the pencil parameter
to $s^e$. Let $B\subset X_L$ be the smooth generic fiber.
It is geometrically integral and contained in the smooth locus of
$X_L$ by openness and properness. Smoothness follows since away from
the node the special member is smooth and the pencil smooths the
node. The chosen curve thus avoids any singularities of $X$ throughout
the argument.
The regular semistable model $\mathcal B$ has special fiber a cycle
$C_0,\ldots,C_{e-1}$ of multiplicity-one components. Here $C_0$
is the normalization of the nodal curve and the other components
are rational curves contracted to the node. Indeed, the local
equation at the node is $xy=s^e$ after a formal change of variables.
The resolution inserts a chain of $e-1$ rational curves between
the two branches, with charts
$x=s^i x_i$, $y=s^{e-1-i}y_i$, $x_i y_i=s$
for $0\le i<e$ as in \cite[Proposition~6.5]{Bruce}.
Choose a coordinate $v$ on $C_a$ with zero at its intersection
with $C_{a+1}$ and pole at its intersection with $C_{a-1}$,
using cyclic indices. Take local frames for $H,M$ near the node
on $X$ and pull them back near $C_a$.

\smallskip\noindent\emph{Support of a coefficient.}
For $j\ge0$ and a nonzero section $g$ of $(M-jH)|_B$ let
$d=n-jD$, necessarily nonnegative. On $\mathcal B$ its divisor,
in the pulled-back line bundle, is
$Z+\sum_i d_i C_i$, where $Z$ is horizontal and effective.
Put $d_e=d_0$ and $\delta_i=d_i-d_{i-1}$ for $1\le i\le e$.
Each component has square $-2$ since it meets its two neighbors
once and the whole fiber has degree zero on it. The pullback
line bundle has degree $d$ on $C_0$ and zero on every other
component. Intersecting with the components gives
\[
 \delta_i-\delta_{i+1}=Z\cdot C_i\ge0\quad(1\le i<e),
 \qquad \delta_1-\delta_e=d-Z\cdot C_0\le d .
\]
As $\sum_i\delta_i=0$, we obtain
\[
 \delta_{a+1}\ge-wd,\qquad \delta_a\le(1-w)d.
\]
Indeed, the sum is at most $e\delta_{a+1}+ad$ and at least
$e\delta_a-(e-a)d$. The nonzero reduction of $s^{-d_a}g$
on $C_a$ is regular off $0,\infty$ and has orders at least
$\delta_{a+1},-\delta_a$ there, respectively. For example, at the
first node the multiplicity along $C_{a+1}$ after division is
$d_{a+1}-d_a$, and the horizontal part can only increase the
order on $C_a$. Thus its Laurent
exponents lie in
\begin{equation}\label{nodal:support}
 [-w(n-jD),(1-w)(n-jD)] .
\end{equation}
This is the cycle case of the support estimate in
\cite[Corollary~3.9]{Bruce}.

\smallskip\noindent\emph{The normal direction.}
Lift $v=1$ on $C_a$ to an $R$-point of $\mathcal B$ in its smooth
locus and lift $v-1$ to a relative parameter vanishing on the
section. Existence follows from smoothness over the complete
ring $R$. The completed ring there is $R[[v-1]]$. Write $Q$ for
the resulting $L$-point on $B$. At $Q$ extend the parameter $v-1$
to $X_L$ and let $z$ be the local equation of $B$ in the chosen
frame for $H$.

Filter $H^0(X_L,M)$ by order along $B$. At level $j$ pick a
basis of the image $W_j$ of
\[
 H^0(X_L,M-jH)\longrightarrow H^0(B,(M-jH)|_B)
\]
and lift it to global sections of $M-jH$. Multiplying these lifts
by the $j$th power of the defining section of $B$ yields a basis
of $H^0(X_L,M)$ as $j$ varies. There are no terms with $j>h$
by ampleness. Indeed, the kernel at level $j$ consists of the
sections at level $j+1$ multiplied by the defining section of $B$.
The resulting successive quotients are precisely the $W_j$.
In the completed local ring the basis elements
are $z^j(g(v)+O(z))$, with $g$ ranging over the chosen basis of
$W_j$.

Introduce an independent parameter $\tau$ and substitute
$z=\tau Uv^{-m}$, using the parameters $(v-1,U-1)$ at $(1,1)$.
The degeneration parameters $s$ and $\tau$ play different roles. We first work over $L$
and reduce in $\tau$ to separate the levels of the filtration.
We then reduce in $s$ to use the support estimate on $C_a$.
Divide each column of level $j$ by $\tau^j$. Modulo the ideal
of weight at least $K$ the resulting columns have coefficients
in $L[[\tau]]$, and at $\tau=0$ they are the jets of
\[
 U^jv^{-mj}g(v),\qquad g\text{ in the chosen basis of }W_j .
\]
These jets are linearly independent over $L$. Otherwise a nonzero
combination $\sum_j U^jv^{-mj}g_j(v)$ with $g_j\in W_j$ would
have order at least $K$. Divide by $s^\rho$, where
$\rho=\min_{g_j\ne0}\ord_{C_a}(g_j)$.
All coefficients are regular near the chosen point because the
only possible poles are on the neighboring components.
Reduction modulo $s$ preserves the jet vanishing. It gives a
nonzero Laurent polynomial since some coefficient survives and
the powers of $U$ are distinct. By \eqref{nodal:support} the
exponents in its $j$th column lie between
\[
 -w(n-jD)-mj=\psi-\alpha j
 \quad\text{and}\quad
 \psi+n-(\alpha+D)j,\qquad \psi=-nw=h(\alpha-m).
\]
This contradicts Lemma~\ref{nodal:rows}.

To spell out the rank comparison, the target is the span of the
monomials $(v-1)^i(U-1)^b$ with $i+tb<K$. In this finite space the
substitution above is well defined coefficient by coefficient in
$\tau$. A nonzero maximal minor at $\tau=0$ remains nonzero over
$L((\tau))$. The column scalings are invertible there. The
substitution is an invertible change of parameters at the
formal arc $v=1$, $z=\tau$, which defines a point of $X$ over
this field. More explicitly, use variables $\xi=v-1$ and $\zeta=U-1$.
The continuous map
\[
 L[[v-1,z]]\longrightarrow L[[\tau,\xi,\zeta]],\qquad
 v-1\longmapsto\xi,\quad
 z\longmapsto\tau(1+\zeta)(1+\xi)^{-m}
\]
restricts to the local ring at $Q$. Setting $\xi=\zeta=0$ and
inverting $\tau$ gives the center. The determinant in
$(\xi,\zeta)$ is $\tau$ there, so after extension to $L((\tau))$
this gives a system of formal parameters at that smooth point.
Thus the injectivity locus for the prescribed finite
jet is nonempty after a field extension, and consequently nonempty
over $\CC$. For fixed $M$, as $t$ varies, there are only countably
many monomial ideals of finite colength. The usual choice of
compatible jets proves the simultaneous assertion.
If $X$ is smooth and $h^1(X,\OO_X)=0$, there are only countably many $M$ as well.
\end{proof}

\begin{remark}[Positive characteristic]\label{hasse}
The assertion of Theorem~\ref{nodal} for a fixed $M$ holds
over any uncountable algebraically closed field. Here are the
details needed in characteristic two. At the node a pencil
parameter is a local equation of the nodal curve times a unit.
The two transverse formal branches give parameters in which
this equation is $xy$, after absorbing the unit. Thus the same
charts apply, and one may take $e$ prime to the characteristic
by choosing $w$ with suitable denominator in the open interval
required by the row count. All orders and the two reductions
are algebraic over the corresponding Laurent series fields.

In Lemma~\ref{nodal:rows} use the coefficients of
$(U-1)^\ell(v-1)^b$ instead of ordinary derivatives. The moments
are now formed with $\binom j\ell\binom kb$, interpreted as
integral binomial coefficients reduced in the ground field.
For any $q$ consecutive integer exponents $d,\ldots,d+q-1$ the matrix
\[
         \left(\binom{d+i}{b}\right)_{0\le b,i<q}
\]
has determinant one. This follows by successive column differences
and Pascal's identity, also for $d<0$. The heights in $R_\ell$
lie in a block of at most $\max(0,\lceil K-t\ell\rceil)$
consecutive integers by the half-open interval estimate.
Pad missing moments by zeros in that block. The indices $j$ on an
individual row are consecutive by the defining inequalities.
The two matrices used in the induction are therefore invertible
in every characteristic. The finite-jet openness argument is
unchanged.
\end{remark}

\subsection{Tangent sections on a fixed complete intersection}

\begin{lemma}\label{nodal:tangent}
Let $X\subset\PP^N$ be a smooth projective surface with $K_X$ nef.
A general tangent hyperplane cuts out an integral curve with a single
ordinary node and no other singularities.
\end{lemma}
\begin{proof}
Consider the incidence variety of pairs $(p,\Lambda)$ for which
the hyperplane $\Lambda$ contains the embedded tangent plane to
$X$ at $p$. It is a projective bundle over $X$ of dimension $N-1$.
Write $Y$ for its image in the dual projective space and let
$\delta=N-1-\dim Y$. At a general pair the differential of the
projection to $Y$ is surjective by generic smoothness.
Differentiating $\Lambda(p)=0$ gives $\dot\Lambda(p)=0$ because
$\Lambda$ contains the tangent plane. Thus the points of contact
at general pairs over $\Lambda$ lie in the annihilator of the
embedded tangent space $T_\Lambda Y$, a linear space of dimension
$\delta$. The general fiber has dimension $\delta$, so its closure
contains this whole linear space. If $\delta>0$, lines cover $X$.
A moving line has nonnegative self-intersection, contradicting
adjunction and nefness of $K_X$.

It follows that $\delta=0$. Since the incidence projection is
proper and generically finite, the image of its nonsmooth locus
is a proper closed subset of $Y$. At a general $\Lambda$ all points
of contact therefore coincide with the unique point in the above
annihilator, and the fiber is reduced. In local coordinates on $X$,
if $f=0$ cuts out this hyperplane section, the contact fiber is
defined by $f=f_u=f_v=0$. Its zero tangent space means that the
Hessian of $f$ is nonsingular. The unique singularity is a node.

The section is connected by ampleness and Kodaira vanishing.
It is reduced since it has isolated singularities. If reducible,
it has two smooth components $A,B$ with $A\cdot B=1$.
Writing $H=\OO_X(1)$, one has $A^2=H\cdot A-1\ge0$ and similarly
for $B$. The Hodge index theorem gives $A^2B^2\le1$.
Hence one component has degree at most two, so it is a smooth
rational curve of nonnegative square. This again contradicts
adjunction.
\end{proof}

\section{The critical slope and the starting surfaces}\label{sec:critical}

At the critical slope an equality is forced if the space of sections
is too large. The converse also holds under a mild hypothesis on one
member of the linear system. We use additive notation for line bundles.

\begin{proposition}[Critical slope]\label{critical}
Let $H$ be ample on a smooth projective surface $X$, put $D=H^2$,
and suppose that $|H|$ contains a smooth connected curve $C$ of
positive genus. Then
\[
 D\in\str(X,H)\quad\Longleftrightarrow\quad h^0(X,H)\le D.
\]
\end{proposition}
\begin{proof}
The quotient by $(v,u^D)$ has dimension $D$. If $h^0(X,H)>D$,
every such jet lies on a member of $|H|$, which violates
\eqref{strict} in degree one.

Conversely, choose $P\in C$ for which $T=H|_C(-DP)$ is not torsion.
The map $P\mapsto\OO_C(DP)$ is nonconstant and the torsion subgroup
of $\Pic^0(C)$ is countable. Write $C=(s=0)$ and choose local
coordinates $(u,v)$ at $P$ with $s=v$ in a trivialization of $H$.
Put $I=(v,u^D)$. For $j\ge1$, a section of $jH$ in $I^j$
restricts to a section of $T^j$ and hence vanishes on $C$.
Dividing by $s$ and using $(I^j:v)=I^{j-1}$, we obtain
\[
 \ker\bigl(H^0(X,kH)\longrightarrow\OO_{X,P}/I^k\bigr)=\CC s^k
 \qquad(k\ge1).
\]
Here and below the displayed maps use the chosen trivialization.

The image of $H^0(X,H)$ in $\CC[u]/(u^D)$ on this jet has
dimension $h^0(X,H)-1<D$. Choose a polynomial $B(u)$ whose class
lies outside the image, and move the jet to
$I_\tau=(v-\tau B(u),u^D)$. Its support may move. In a small
analytic chart, substitution of $v+\tau B(u)$ for $v$ identifies
the targets of the evaluation maps modulo $I_\tau^k$ with the
fixed space $\CC\{u,v\}/I^k$.

Fix $k$. If these maps all had nonzero kernel near $\tau=0$,
the kernel would have constant dimension one by semicontinuity.
A local holomorphic generator $s^k+\tau g+O(\tau^2)$ would satisfy
\[
 g\equiv-kB(u)v^{k-1}\pmod{I^k}.
\]
For $k>1$, restriction to $C$ again gives a section of $T^k$,
so we can divide by $s$ and use the same colon identity.
After $k-1$ divisions we obtain a section of $H$ restricting to
$-kB(u)$ modulo $I$, a contradiction. This also covers $k=1$.
Since $I^k=\{\nu_{1,D}\ge kD\}$, openness for each $k$ and a
countable intersection prove the assertion.
\end{proof}

In particular $d\in\str(d)$ for $d\ge4$. The first-order variation
removes the section left by the restriction argument at the endpoint
in \cite[Lemma~4.5]{Rollenske}.

\begin{theorem}[All divisor classes at the endpoint]\label{fixed:endpoint}
Under the hypotheses of Proposition~\ref{critical}, assume in addition
that $h^1(X,\OO_X)=0$ and $h^0(X,H)\le D$. At a very general point
with very general parameters, every nonzero effective divisor $F$
satisfies
\begin{equation}\label{fixed:one}
 \nu_{1,D}(F)<H\cdot F.
\end{equation}
Here the valuation is evaluated on any local equation of $F$.
\end{theorem}
\begin{proof}
The group $\Pic(X)$ is countable by the exponential sequence.
We may thus choose $P\in C$ so that, for every line bundle $M$
with $n=H\cdot M>0$,
\begin{equation}\label{fixed:avoid}
 M|_C\not\simeq\OO_C(nP).
\end{equation}
Indeed, for each $M$ the excluded set is finite, since $C$ has
positive genus. Use coordinates $(u,v)$ with $C=(v=0)$ at $P$.
Write $F=aC+G$, where $G$ does not contain $C$. If $G\ne0$,
restriction to $C$ gives
\[
 \nu_{1,D}(G)\le \ord_P(G|_C)<H\cdot G.
\]
The last inequality follows from \eqref{fixed:avoid} applied to
$\OO_X(G)$, since equality would concentrate the entire intersection
at $P$. As $\nu_{1,D}(C)=D$, the only possible failures
at this particular jet are $F=aC$.

For each $M$ with $H\cdot M>0$ and $M\not\simeq aH$ for any
positive integer $a$, this proves injectivity of evaluation on
$H^0(X,M)$ modulo the ideal of weight at least $H\cdot M$.
Injectivity persists on a nonempty open set of jets. For the
remaining countably many systems $|aH|$, Proposition~\ref{critical}
gives the required open sets, which need not contain the original
jet. Intersecting them all proves \eqref{fixed:one}.
\end{proof}

\subsection{The starting surfaces}\label{elliptic}

Here are the strict bounds needed for the covering arguments. They
also follow from the elliptic interpolation of Tevelev and Rollenske
\cite{Tevelev,Rollenske}. We derive them from Theorem~\ref{nodal}
so that the status of equality is explicit.

\begin{proposition}\label{input}
For the surfaces in the table, every rational slope strictly larger
than $\ell$ belongs to $\str(S,H)$. The del Pezzo surfaces in the
third row are very general.
\begin{center}
\begin{tabular}{@{}llrr@{}}
\toprule
$S$ & $H$ & $a$ & $\ell=(aH)^2$\\
\midrule
$\PP^2$ & $\OO(1)$ & 3 & 9\\
$\PP^1\times\PP^1$ & $\OO(1,1)$ & 2 & 8\\
del Pezzo of degree $e$, $1\le e\le4$ & $-K_S$ & 1 & $e$\\
$\PP(1,1,2)$ & $\OO(2)$ & 2 & 8\\
$\PP(1,2,3)$ & $\OO(6)$ & 1 & 6\\
\bottomrule
\end{tabular}
\end{center}
\end{proposition}
\begin{proof}
Use Theorem~\ref{nodal} with polarization $aH$ and $M=kH$.
The threshold is $(akH^2)\sqrt{\frac{t}{\ell}}=k\sqrt{tH^2}$.
For the first row take a nodal cubic. For the second, blow up
two general smooth points of a nodal cubic and contract the line
through them. The resulting quadric is $\PP^1\times\PP^1$,
and the image of the cubic is a nodal anticanonical curve.
Indeed, its strict transform meets the contracted line transversely
at just one point, away from the node.

For the third row blow up $9-e$ general smooth points of an
integral nodal cubic. The points can be taken in del Pezzo position.
For clarity, on a fixed such cubic the collinearity of three points,
the existence of a conic through six, and the existence of a cubic
through eight singular at one of them are proper conditions. By
restriction to the cubic, each requires a specified positive
combination of the points to represent a fixed line bundle of the
same degree. This is a proper condition in the generalized Jacobian
$\CC^*$. Varying any one of the points in that combination
changes this class by a nonconstant power map. In the last test the original cubic is smooth at the
chosen point and so cannot be the cubic singular there.
The strict transform is anticanonical. The node is not a base
point. Indeed on the cubic the line bundle cut out by cubics minus
the chosen points has degree $e$ and admits a section nonzero at the
node. On the normalization one can prescribe the two branch values
compatibly since $e\ge1$. Such a section lifts by the plane cubic
restriction sequence. This gives the bound on a special smooth
del Pezzo surface and hence on a very general one, by openness of
the jet conditions. In this family $h^0(-kK_S)$ is constant by
Kodaira vanishing and Riemann--Roch. We use the standard models and
the general position criterion of \cite[Chapter~8]{Dolgachev}.

In the last two rows use respectively the curves
\[
 w^2=xy(x-y)^2\quad \text{in }[x:y:w],\qquad
 y^2=x^2(x+z^2)\quad \text{in }[z:x:y].
\]
Each is integral, avoids the singular points of the ambient surface
and has a single ordinary node, as is seen in the charts $y=1$
and $z=1$, respectively. The indicated polarizations are Cartier
and their multiples in the table are base point free.
\end{proof}

\begin{corollary}\label{large}
For a hypersurface of degree $d\ge4$, every rational slope $t>d$
belongs to $\str(d)$.
\end{corollary}
\begin{proof}
Apply Lemma~\ref{nodal:tangent} and Theorem~\ref{nodal} with $M=kH$.
\end{proof}

\section{Cyclic covers and weighted planes}\label{covers}
We use two orientations of a cyclic cover. The notation
$\str(S,H)$ refers throughout to strict bounds on every graded piece.

\begin{lemma}[Two choices of weights]\label{cyc}
Let $(S,H)$ be a very general smooth complete intersection surface,
allowing also the plane, and let $b\ge2$. Write $N=h^0(S,bH)-1$.
Adjoining an equation of degree $b$ gives a complete intersection
family in one more projective dimension. A rational $t\ge1$ belongs
to its strict range if either of the following conditions holds.
\begin{align}
 &bt\in\str(S,H),\qquad bt\le N,\label{up}\\
 &R_b(t):=\max\{\frac{b}{t},\frac{t}{b}\}\in\str(S,H).\label{down}
\end{align}
\end{lemma}
\begin{proof}
A general curvilinear scheme of length $l\le N$ lies on a member
of $|bH|$ smooth at its support. Indeed, take a smooth integral
$B\in|bH|$. The restricted space on $B$ has dimension $N$.
Its vanishing sequence at a general point is $0,\ldots,N-1$
by the Wronskian criterion in characteristic zero. Thus evaluation
on the length-$l$ jet in $B$ is onto, and the equation of $B$
supplies an independent transverse derivative. This rank condition
is open on the jet space.

For a polynomial representative $F$ of such a member, adjoin the
equation $s^b=F$. Projection to $S$ is finite of degree $b$.
At the branch point the unique point upstairs is smooth. The cover
is integral. Indeed, all components dominate the base by finiteness and
purity of dimension, they all contain the smooth point, and a
complete intersection has no embedded components.
Locally the map is $(u,s)\mapsto(u,F=s^b)$.
For \eqref{up} give $(u,s)$ weights $(1,t)$ and interpolate the
jet of length $\lceil bt\rceil$ on the base.
For \eqref{down} give $(u,s)$ weights $(t,1)$.
When $t<b$, the high-weight base parameter $F$ must contain a jet
of length $\lceil \frac{b}{t}\rceil\le b$, which is possible since $N\ge b$.
When $t>b$ choose $u$ to define the selected jet and $F$ transverse
to it. At $t=b$ only ordinary order on the base is involved.
Apply Lemmas~\ref{lem:monomial} and \ref{spec}.
\end{proof}

\begin{lemma}[The endpoint of a cyclic construction]\label{cyclicendpoint}
Let $(S,H)$ be a smooth complete intersection surface, allowing
also the plane. Suppose that $|aH|$ contains a smooth connected
curve of positive genus and that
\[
 e=a^2H^2>b>a\ge1.
\]
On adjoining an equation of degree $b$, the strict range of the
resulting family contains $\frac{e}{b}$.
\end{lemma}
\begin{proof}
Choose a smooth $B=(v=0)\in|aH|$ of positive genus, and a point
$P\in B$ for which $(aH)|_B(-eP)$ is not torsion.
Choose linear forms $\ell,u$ with $\ell(P)\ne0$ and $\frac{u}{\ell}$
a parameter on $B$ at $P$. Suppress the trivialization by $\ell$
when working locally. Put $c=aH^2$. In coordinates $(u,v)$,
for $0\ne G\in H^0(S,mH)$, $m\ge0$, we have
\[
  \nu_{1,e}(G)\le cm,
  \qquad\text{with equality only if }a\mid m
  \text{ and }G\in\CC v^{\frac{m}{a}}.
\]
Indeed, when $m>0$, order at least $cm$ forces the restriction
to $B$ to vanish. The degree-zero bundle $(mH)|_B(-cmP)$ is
nontrivial since its $a$th power is the $m$th power of the
chosen non-torsion bundle. Division by $v$ reduces $m$ by $a$
and the threshold by $e=ca$, proving the assertion by induction.

In one more projective coordinate $s$, consider the family
\[
 X_\tau:\quad s^b=\ell^{b-a}v+\tau s^{b-1}u
\]
over $S$. The equation is monic and projection is finite flat.
At the marked point above $P$ we have $v=s^b-\tau s^{b-1}u$,
so $(u,s)$ are parameters and the fiber over $P$ has just one
point. Each surface is integral by the component argument in
Lemma~\ref{cyc}. In every fiber a section of degree $k$ is uniquely
\[
  \sum_{j=0}^{b-1} s^j G_j,\qquad
  G_j\in H^0(S,(k-j)H),
\]
with negative degrees understood to give zero. This follows from
the free basis $1,s,\ldots,s^{b-1}$ of the local algebra, with
the corresponding twists on $S$.

Give $(u,s)$ weights $(b,e)$. The threshold in degree $k$ is
$bck$, since the new degree is $bH^2$. At $\tau=0$ the summands
have disjoint $s$-exponents modulo $b$. Each nonzero summand has order
\[
 ej+b\nu_{1,e}(G_j)\le bck-c(b-a)j.
\]
Thus evaluation modulo terms of order at least $bck$ is injective
unless $a\mid k$. If $k=ah$, its kernel is exactly $\CC v^h$.

If this kernel were nonzero for all small $\tau$, its dimension
would be constantly one near zero. Choose a holomorphic generator
with initial section $v^h$ in the above fixed direct sum.
Its derivative must cancel the derivative of
$(s^b-\tau s^{b-1}u)^h$ at zero. The latter is
$-h u s^{bh-1}$, of weight $bck-e+b<bck$.
In the residue class $b-1$ of the exponent of $s$, cancellation
requires a section $G\in H^0(S,(k-b+1)H)$ with
\[
  s^{b-1}G(u,s^b)\equiv h u s^{bh-1}
     \pmod{\{\nu_{b,e}\ge bck\}}.
\]
This forces $\nu_{1,e}(G)=e(h-1)+1=c(k-a)+1>c(k-b+1)$,
a contradiction. Lemma~\ref{spec} finishes the proof.
\end{proof}

In particular \eqref{up} on the plane gives
\begin{equation}\label{planeinterval}
        9<dt\le \frac{d(d+3)}{2}\quad\Longrightarrow\quad t\in\str(d).
\end{equation}
The following interpolation argument allows us to use singular
weighted planes as well.

\subsection{Weighted polynomial interpolation}
Let $a\leq b$ be positive integers, and put
\[
 V_d(a,b)=\operatorname{span}_{\CC}\{x^iy^j:i,j\geq0,\ ai+bj\leq d\},
 \qquad n_d(a,b)=\dim V_d(a,b).
\]
We view this as the space of affine equations obtained from weighted homogeneous polynomials of degree $d$ on $\PP(1,a,b)$ in the chart of its weight-one coordinate.

\begin{lemma}\label{lem:interpolation}
Assume $d\geq b$ and $1\leq\ell\leq n_d(a,b)-1$. A general length-$\ell$ curvilinear scheme in the affine chart is contained in a curve defined by a member $F\in V_d(a,b)$ whose partial derivative in the second coordinate is nonzero at the support.
\end{lemma}
\begin{proof}
Put $M=\lfloor \frac{d}{a}\rfloor$ and consider the graph $y=x^M$ near $(1,1)$. The polynomial $F_0=y-x^M$ belongs to $V_d(a,b)$. The kernel of restriction of $V_d(a,b)$ to this graph is the one-dimensional space $\CC F_0$. Indeed, a polynomial in the kernel is divisible by $F_0$, and the weighted degree of $F_0$ is at least $aM>d-a$. Since weighted degree is additive on nonzero products and every nonconstant polynomial has weight at least $a$, the quotient must be constant.

The restricted space therefore has dimension $n_d(a,b)-1$, and is spanned by distinct powers of $x$. The first $\ell$ Taylor coefficients at $x=1$ give a surjective map to $\CC^\ell$ since on any $\ell$ distinct exponents the square matrix of the derivatives of orders $0,\ldots,\ell-1$ is a Vandermonde matrix in the exponents, up to row operations and nonzero row factors. Since $(F_0)_y=1$, adjoining the value of the transverse derivative gives a surjective map to $\CC^{\ell+1}$. Surjectivity persists on a nonempty Zariski open set of curvilinear jets with nonvertical tangent. Choosing zero Taylor coefficients and nonzero transverse derivative proves the assertion.
\end{proof}

\begin{remark}\label{rem:normalize}
The automorphisms of $\PP(1,a,b)$ induced in the affine chart by translating the first coordinate and adding a polynomial of degree at most $\lfloor \frac{b}{a}\rfloor$ in that coordinate to the second allow the supporting point to be placed at $(0,0)$ and the graph to be normalized to vanish to order $\lfloor \frac{b}{a}\rfloor+1$. They preserve the weighted polynomial spaces and the polarization. In particular, these changes may be made after selecting a curvilinear scheme that satisfies both the minimality and interpolation conditions. The automorphisms are obtained by homogenizing the indicated translations in the weight-one coordinate.
\end{remark}

\begin{proposition}\label{weighted}
Set $N_{ab}=n_d(a,b)-1$. Each row of the table is a sufficient
condition for $t\in\str(d)$, where $d\ge4$, $t\ge1$ is rational.
\begin{center}
\renewcommand{\arraystretch}{1.4}
\begin{tabular}{@{}clll@{}}
\toprule
 & Base & Range of the base slope & Additional condition\\
\midrule
I & $\PP(1,1,2)$ & $8<\frac{2d}{t}\le N_{12}$ & \\
II & $\PP(1,1,2)$ & $8<\frac{dt}{2}\le N_{12}$ & \\
III & $\PP(1,2,3)$ & $6<\frac{6d}{t}\le N_{23}$ & $t>3$\\
IV & $\PP(1,2,3)$ & $6<\frac{dt}{6}\le N_{23}$ & \\
\bottomrule
\end{tabular}
\end{center}
\end{proposition}
\begin{proof}
Use base coordinates $[y:A:B]$ of weights $(1,a,b)$ and the
polarization $H_0=\OO(ab)$, with $H_0^2=ab$.
For the indicated base slope $T$ choose a very general jet of length
$\lceil T\rceil$ satisfying the strict bound from Proposition~\ref{input}.
By Lemma~\ref{lem:interpolation} and Remark~\ref{rem:normalize}
there is a form $P$ of weighted degree $d$ with
\[
 P(1,A,B)=(B-\psi(A))J(A,B),\qquad
 J(0,0)\ne0,\qquad \ord\psi\ge 1+\lfloor \frac{b}{a}\rfloor .
\]
The support is $A=B=0$ and $(A,P)$ gives the chosen valuation.

On $\PP^3$ with coordinates $[x:y:u:v]$ take
$X_0=\{L^d+P(y,A,B)=0\}$ and $f=[y:A:B]$ with the following data.
The parameters in the fifth column are ordered by weights $(1,t)$.
The last two columns give the initial forms of the base parameters.
\[
\begin{array}{c|ccc|c|cc}
 & L&A&B&\text{parameters}&\init A&\init P\\ \hline
 \mathrm{I}&v&x&yv-u^2&(u,x)&x&-u^{2d}\\
 \mathrm{II}&v&x&yx-u^2&(u,v)&u^2&-v^d\\
 \mathrm{III}&x&yv-u^2&y^2x-v^3&(u,A)&A&-u^{6d}\\
 \mathrm{IV}&v&x^2&y^2x-u^3&(u,v)&u^6&-v^d
\end{array}
\]
In each row $y=A=B=L=0$ has no projective solution, so the map
is everywhere defined. Its pullback of $H_0$ is $\OO_{X_0}(ab)$,
whence it is finite and surjective. The fiber over $[1:0:0]$
consists only of $Q=[0:1:0:0]$.
In the affine chart $y=1$ the equation has nonzero derivative in $v$
in row I and in $x$ in rows II and IV. In row III use ambient
coordinates $(u,A,B)$ and differentiate in $B$. Thus $Q$ is smooth
with the indicated parameters. The component argument of
Lemma~\ref{cyc} gives integrality and the projection formula gives
$\deg f=abd$.

We verify the initial forms, writing $w$ for the source valuation.
In row I, $v=u^2+\psi(x)-\frac{v^d}{J}$, where $w(\psi(x))\ge3t$.
Thus $\init_w v=u^2$. In row II,
$x-\psi(x)=u^2-\frac{v^d}{J}$ has initial form $u^2$, since $dt>2$.
In row IV the equation is $x-\psi(x^2)=u^3-\frac{v^d}{J}$ and $dt>3$,
so $\init_w x=u^3$.
Finally in row III one has
\[
 v=A+u^2,\qquad x=B+v^3,\qquad
 (B-\psi(A))J=-(B+v^3)^d .
\]
Here $\init_w v=u^2$ and $w(\psi(A))\ge2t>6$. If $w(B)\le6$,
the two sides of the last equation have values $w(B)$ and at least
$d\,w(B)$, respectively. Hence $w(B)>6$ and $\init_w x=u^6$.
In all four rows the two exponents multiply to $abd$ and the ratio
of the second base weight to the first is $T$. After reordering
parameters where necessary, Lemma~\ref{lem:monomial} transfers
strictness to $ab$ times the hyperplane class. Taking powers and
applying Lemma~\ref{spec} finishes the proof.
\end{proof}

\section{The hypersurface ranges}\label{ranges}
\begin{proposition}\label{hypval}
The strict ranges of hypersurfaces satisfy
\begin{align*}
\str(4)&= (1,\infty)\cap\QQ,\\
\str(5)&\supset [1,\frac{5}{4}]\cup[\frac{9}{5},\frac{22}{5}]\cup[5,\infty),\\
\str(d)&=[1,\infty)\cap\QQ\qquad(d\ge6).
\end{align*}
All ranges in this proposition are taken in the rational numbers.
\end{proposition}
\begin{proof}
By Corollary~\ref{large} and Proposition~\ref{critical} all $t\ge d$ are covered.
We treat the intervals below $d$.

\smallskip\noindent\emph{Degree four.}
Take a very general degree-one del Pezzo surface
\[
 S=\{w^2=f_6(a,b,z)\}\subset\PP(1,1,2,3),\qquad A=\OO_S(1).
\]
By Proposition~\ref{input}, all rational $t>1$ give the strict
bound on $S$. Put $q=XZ-Y^2$ in coordinates $X,Y,Z,U$ on $\PP^3$.
Choose a quartic $G$ with
\[
 G(a^2,ab,b^2,z)=a^2 f_6(a,b,z).
\]
Such a form exists since the even subring of $\CC[a,b,z]$,
with weights $1,1,2$, is generated by $a^2,ab,b^2,z$.
Consider the quartics
\[
                         q^2=\tau^2 G.
\]
Introduce a variable $W$ of degree two by $q=\tau W$, $W^2=G$.
For $\tau\ne0$ this is just the quartic. At zero, on $X=1$, it
is the chart $a=1$ of $S$, with $Y=b$, $Z=b^2$, $U=z$ and $W=w$.
Choose a strict jet there with $w\ne0$. The two equations have
invertible Jacobian in $(Z,W)$ at this point, so the marked point
and parameters lift formally in $\tau$.

For each $l\ge0$ take monomials in $X,Y,Z,U$ of degree $l$
with $Y$-exponent at most one. They restrict to a basis of the
even forms of weight $2l$ in $a,b,z$, of dimension $(l+1)^2$.
Use these monomials in degree $k$, and also $W$ times those
in degree $k-2$ when $k\ge2$. Their restrictions at zero are
independent in $H^0(S,2kA)$, since $W$ pulls back to $aw$.
Their number is $(k+1)^2+(k-1)^2=2k^2+2$, precisely the Hilbert
function of a quartic for $k\ge1$. The strict threshold is
$2k\sqrt t$. A nonzero jet minor at zero stays nonzero over
$\CC((\tau))$, where we replace $W$ by $q/\tau$.
Lemma~\ref{intminor} proves the assertion for quartics.
At $t=1$ a tangent plane section attains the bound, so this range
is exact.

\smallskip\noindent\emph{Degree five.}
Here $N_{12}=11$. Rows I and II of Proposition~\ref{weighted}
give $[1,\frac{5}{4})$ and $(\frac{16}{5},\frac{22}{5}]$, respectively, and
\eqref{planeinterval} gives $(\frac{9}{5},4]$.

The slope $\frac{9}{5}$ follows from Lemma~\ref{cyclicendpoint} applied
to a smooth plane cubic with $b=5$. We treat the other endpoint
$\frac{5}{4}$ by deforming row I. On $W=\PP(1,1,2)$, in coordinates
$[y:x:B]$, take a smooth elliptic quartic $E=(P=0)$ avoiding
the vertex. Put $M=\OO_W(2)$. Choose $Q\in E$ with
$M|_E(-4Q)$ non-torsion, in the chart $y=1$ and unramified over
the $x$-line. By Remark~\ref{rem:normalize} take $Q=(0,0)$
and write $P=(B-\psi(x))J$ locally, with $J$ a unit and
$\ord\psi\ge3$. For a nonzero weighted form $G$ of degree $m$
we have, in parameters $(x,P)$,
\[
 \nu_{1,8}(G)\le2m,
 \qquad\text{with equality only if }4\mid m
 \text{ and }G\in\CC P^{\frac{m}{4}}.
\]
Indeed, for $m=2n$ restriction to $E$ forces a section of $nM$
of order at least $4n$ to vanish on $E$ if $n>0$. Dividing by
$P$ reduces $n$ by two and the threshold by eight. For odd $m$
apply the even case to $G^2$.

Set $B=yv-u^2$ and consider the quintics
\[
 v^5+yP(y,x,B)-\tau xv^4=0.
\]
As in row I, the map to $W$ is finite, the fiber over $Q$ is a
single smooth point with parameters $(u,x)$, and each model is
integral. Its graded ring is free over $\CC[y,x,B]$ with basis
$u^i v^j$ for $0\le i<2$, $0\le j<5$, by the monic relations
for $v^5$ and $u^2$. At $\tau=0$ give $(u,x)$ weights $(4,5)$.
In the chart $y=1$, we have $\init v=u^2$ and $P=-v^5$.
Thus the base parameters $(x,P)$ have initial terms $x,-u^{10}$.
A nonzero summand $u^iv^jG_{k-i-j}$ of degree $k$ has order
at most
\[
 4i+8j+10(k-i-j)=10k-6i-2j.
\]
The initial terms of distinct summands cannot cancel, since the
$u$-exponents are congruent to $i+2j$ modulo ten.
The only possible kernel modulo terms of order at least $10k$
is therefore $\CC P^h$ when $k=4h$.

As in Lemma~\ref{cyclicendpoint}, a persistent kernel would require
a correction section cancelling the derivative of $P^h$ in the
fixed parameters. Here $P=-v^5+\tau xv^4$, so the derivative has
initial term $h(-1)^{h-1}xu^{10h-2}$. Indeed, implicit
differentiation gives
$(5v^4+P_B)\dot v=xv^4$ at zero, with the factor on the left a
unit, so differentiating $v$ contributes only higher terms.
The displayed term has weight $40h-3$ and $u$-exponent congruent
to eight modulo ten. Hence the correction would need a summand
with $(i,j)=(0,4)$ of order $40h-3$, whereas every such nonzero
summand has order at most $40h-8$. This contradiction and
Lemma~\ref{spec} prove the endpoint.

\smallskip\noindent\emph{Degree six.}
We first prove that a very general double plane
$Y=\{w^2=G_6(x,y,s)\}\subset\PP(1,1,1,3)$ with $L=\OO_Y(1)$
has all rational slopes $T\ge1$ in its strict range except possibly $2$.
Start with a very general degree-one del Pezzo surface
\[
 S=\{w^2=z^3+f_4(x,y)z+g_6(x,y)\}\subset\PP(1,1,2,3).
\]
Adjoin $s^2=z+a_2(x,y)$ and eliminate $z$. The result is a double
plane of the displayed type, with $L$ the pullback of $-K_S$.
On the chart $y=1$, away from $w=0$, $(x,z)$ are parameters.
For $1\le T<2$, choose the branch $z+a_2$ through a strict jet
of slope $\frac{2}{T}$, which only requires matching a graph of length at
most two in $x$. For $T>2$ take the branch transverse to the
jet of slope $\frac{T}{2}$. Both slopes exceed one. Giving $s$ weight one
and the other parameter weight $T$ proves the claim by the same
local argument as \eqref{down} and specialization. The chosen branch
is smooth at the marked point, so the special cover is integral.

Next adjoin $v^3=w+a_3(x,y,s)$ on $Y$. Eliminating $w$ gives
the sextic $(v^3-a_3)^2=G_6$ in $\PP^3$.
The orientation \eqref{down} requires the slope $R_3(t)$ on $Y$,
and hence works except at $t=\frac{3}{2},6$. The required branch jet when
$t<3$ has length at most three. On the \'etale plane chart cubics
can interpolate any such general jet together with the transverse
derivative by Lemma~\ref{lem:interpolation}.
At $t=\frac{3}{2}$ use \eqref{up}. The resulting base slope $\frac{9}{2}$ requires
a length-five jet, still within the capacity of plane cubics.
The slope six was already treated by Proposition~\ref{critical}.

\smallskip\noindent\emph{Degree seven.}
Here $N_{12}=19$ and $N_{23}=7$. In order of increasing slope,
row I, \eqref{planeinterval}, rows II, IV and III give
\[
 [1,\frac{7}{4}),\quad (\frac{9}{7},5],\quad(\frac{16}{7},\frac{38}{7}],\quad
 (\frac{36}{7},6],\quad[6,7).
\]
Their union is $[1,7)$.

\smallskip\noindent\emph{Degrees at least eight.}
Row I covers $[1,\frac{d}{4})$ since $N_{12}\ge2d$, as follows from
$n_{2j}(1,2)=(j+1)^2$ and $n_{2j+1}(1,2)=(j+1)(j+2)$.
This overlaps \eqref{planeinterval}. For $\frac{d+3}{2}<t<d$ use
row III. Indeed $\frac{6d}{t}<\frac{12d}{d+3}$, which is at most $N_{23}$
for $d=8,9$ by the values $9,11$, and for $d\ge10$ by
$N_{23}\ge13$. This proves the proposition.
\end{proof}

\section{Complete intersections of low degrees}\label{low}
\subsection{A triple cover of a singular double plane}

\begin{proposition}\label{sixnew}
One has $[1,\frac32)\cap\QQ\subset\str(2,3)$.
\end{proposition}
\begin{proof}
Let $g=x^3+y^3+z^3$ and consider
\[
 S=\{w^2=xg(x,y,z)\}\subset\PP(1,1,1,2),\qquad A=\OO_S(1).
\]
The branch divisor of the double plane consists of a smooth
cubic and a transverse line. The three crossings give ordinary
double points and $S$ is normal. We have $A^2=2$.
A general tangent line of the cubic avoids the crossings, is
not a flex tangent and meets the branch line off the cubic.
Its inverse image is integral, since the branch polynomial on
the line has two simple roots in addition to its double root.
It has just one node and is contained in the smooth locus of $S$.
The linear system $|A|$ is base point free. Theorem~\ref{nodal}
therefore gives the strict bound at every slope greater than two.

We explain why a general length-three jet on $S$ lies on
$w+x\ell=0$, smooth at its support, for a linear form $\ell$.
In the chart $x=1$ off $w=0$, use the plane parameters $y,z$.
On a jet with nonzero plane curvature, the restrictions of
$1,y,z$ are independent. The unique interpolant $\ell$ thus
varies regularly there. The transverse derivative is nonzero
on a nonempty open set. Indeed at $(y,z,w)=(1,0,\sqrt2)$
take $y=1+h$, $z=h^2$ modulo $h^3$. The $z$-derivative of
$w+\ell$ is then $-\frac12 w_{yy}=-\frac{15\sqrt2}{32}\ne0$, by $w^2=1+y^3+z^3$.

Fix $1\le t<\frac32$ rational. Since $2<\frac3t\le3$, we may
choose such a jet in the strict locus for $\frac3t$.
In $\PP^4$ with coordinates $x,y,z,a,b$ take the intersection
\begin{equation}\label{eq:sexticcover}
          a^2=xb,\qquad b^3-2ab\ell+x\ell^2=g.
\end{equation}
The identity $(ab-x\ell)^2=xg$ defines a morphism to $S$ by
$w=ab-x\ell$. Indeed $x=y=z=0$ would force $a=b=0$.
The pullback of $A$ is the hyperplane bundle, so the morphism
is finite. On $x=1$ it is given by
\[
                      b=a^2,\qquad a^3=w+\ell .
\]
In particular the fiber over the marked point consists of a
single smooth point. Every component of \eqref{eq:sexticcover} has dimension at least two
and hence dominates $S$ by finiteness. Thus the intersection
has pure dimension two and only one component. It is generically
reduced and has no embedded components, being a complete
intersection. The morphism has degree three, also clear on the
displayed chart.

Write $(u,w+\ell)$ for parameters on $S$. Give $(a,u)$ upstairs
weights $(1,t)$. The restricted weights downstairs are $(t,3)$,
and Lemma~\ref{lem:monomial} gives the strict bound
$k\sqrt{6t}$ in degree $k$. Lemma~\ref{spec} proves the result.
\end{proof}

\subsection{Three quadrics in characteristic two}\label{sec:eightspecial}

A double plane with its polarization doubled gives the right dimensions
in every degree. The associated map has degree two onto the Veronese
surface. To recover the missing sections we lift a basis through
explicit local equations, comparing ranks at a smooth marked point.

\begin{proposition}\label{eightnew}
For three quadrics one has $[1,2)\cap\QQ\subset\str(2,2,2)$.
\end{proposition}
\begin{proof}
Work over an uncountable algebraically closed field $K$ of
characteristic two. Fix $1\le t<2$ rational.

\smallskip\noindent\emph{A double plane and its marked jet.}
In $\PP(1,1,2,3)$ with coordinates $a,b,z,w$, set
\[
 S:\quad w^2+bzw=z^3+ab^5+a^5b+a^6,\qquad A=\OO_S(1).
\]
The surface is smooth. On $b=1$ the simultaneous vanishing of
the partials in $w,z,a$ forces $z=w=0$, $a=1$, which fails the
equation. On $a=1,b=0$ the $z$-partial would force $z=0$, and
the $b$-partial is then one. At $a=b=0$ both $z,w$ are nonzero,
the ambient space is smooth and the $z$-partial is nonzero.
In particular $A$ is a line bundle. The surface is integral
since any two hypersurface components would meet.
The divisor $a=0$ is integral with its only singularity an ordinary
node at $b=1,z=w=0$. Indeed on that chart it has equation
$w^2+zw=z^3$ and $z=(\frac{w}{z})^2+\frac{w}{z}$ off the node.
The divisor of $b$ misses the node, and cuts the divisor $a=0$
transversely at the unique point with $a=b=0$. Thus $A^2=1$.

On $a=1$, off $bz=0$, the functions $b,z$ are local parameters.
Use Theorem~\ref{nodal} in the form of
Remark~\ref{hasse}, with slope $\frac2t>1$. Only a length-two
jet is needed. Choose its support $P_0$ and a nonvertical tangent
in the strict locus. There is a binary quadratic $q(a,b)$ such
that $z+q(1,b)$ vanishes along that jet, since one may prescribe
its constant and linear coefficients at $b(P_0)$. Put
$u=b-b(P_0)$ and $v=z+q(1,b)$. We have
\[
 \nu_{t,2}(g)< j\sqrt{2t}\qquad
 (0\ne g\in H^0(S,jA),\ j\ge1)
\]
in $(u,v)$. Adjoin $c^2=z+q(a,b)$ and eliminate $z$. This gives
a double plane
\begin{equation}\label{eq:binaryplane}
 Y:\quad w^2+L_3(a,b,c)w=F_6(a,b,c),\quad
 L_3=b(c^2+q(a,b)),\qquad M=\OO_Y(1)
\end{equation}
in $\PP(1,1,1,3)$. The cover of $S$ is finite locally free with
basis $1,c$ in a local trivialization. Since $v$ has order one
at $P_0$, it cannot be a square in the function field. Thus the
generic algebra is a field and the cover is integral.
At the point above $P_0$, $c,u$ are parameters and $M$ is the
pullback of $A$. Every nonzero degree-$j$ form on $Y$ squares
to the pullback of a nonzero degree-$2j$ form on $S$.
Substitution $v=c^2$ therefore gives
\begin{equation}\label{eq:binarybound}
 \nu_{1,t}(s)< j\sqrt{2t}\qquad
 (0\ne s\in H^0(Y,jM))
\end{equation}
in $(c,u)$. Indeed the weighted order of the square is twice
that of $s$. The monic double-plane equation gives unique
representatives $P_j(a,b,c)+wP_{j-3}(a,b,c)$ for all sections.

\smallskip\noindent\emph{Deforming the three quadrics.}
Use coordinates $X,Y_1,Z,U,V,B$ on $\PP^5$ and column vectors
\[
 P=\begin{pmatrix} XU+VB\\Y_1V+BU\\ZB+UV\end{pmatrix},
 \qquad
 Q^0=\begin{pmatrix} U^2+Y_1 Z\\ V^2+XZ\\ B^2+XY_1\end{pmatrix}.
\]
Write $\rho=(a^2,b^2,c^2,bc,ca,ab)$.
There are a constant $3\times3$ matrix $J$ and a column of three
quadratic forms $Q$ in the six coordinates such that
\begin{align*}
 L_3&=(a^2,b^2,c^2)J(a,b,c)^{\mathsf T},\\
 F_6&=(a^2,b^2,c^2)Q(\rho).
\end{align*}
Indeed $L_3$ has no $abc$ term, and every sextic monomial is
divisible by a square, with quartic quotient a product of two
quadratic monomials. With parameter $\tau$ take the three quadrics
\begin{equation}\label{eq:veronese}
                  Q^0=\tau JP+\tau^2 Q .
\end{equation}

On $X=1$ set $B=b$, $V=c$ and introduce variables $w,R_1,R_2,R_3$
by the following auxiliary equations, where $R=(R_1,R_2,R_3)^{\mathsf T}$.
\begin{align}
 U&=bc+\tau w,\qquad Y_1=b^2+\tau^2R_3,\qquad
 Z=c^2+\tau^2R_2,\notag\\
 R&=J(w,bw+\tau cR_3,cw+\tau bR_2)^{\mathsf T}
               +Q(1,Y_1,Z,U,c,b),\label{eq:auxiliary}\\
 w^2&=R_1+b^2R_2+c^2R_3+\tau^2R_2R_3.\notag
\end{align}
For $\tau\ne0$ these equations are isomorphic to the affine
chart of \eqref{eq:veronese}. In fact
$P=\tau(w,bw+\tau cR_3,cw+\tau bR_2)^{\mathsf T}$ and
$Q^0=\tau^2R$, which also give the inverse. At $\tau=0$ the
three $R_i$ are determined by $b,c,w$, and the last equation is
exactly \eqref{eq:binaryplane} with $a=1$. Its $w$-derivative is
$L_3(1,b,c)=bz$, nonzero at the chosen point. Hence the four
equations after substitution have invertible Jacobian in $(R,w)$.
With $b=b(P_0)+u$ they can be solved in $K[[\tau,c,u]]$.
Setting $c=u=0$ gives a marked point over $K((\tau))$, with
parameters $c,u$.

\smallskip\noindent\emph{The sections that survive.}
For $k\ge1$ a basis of $H^0(Y,2kM)$ consists of all plane
monomials of degree $2k$ together with $w$ times those of degree
$2k-3$, omitting the latter if $k=1$. The number is
\[
             \binom{2k+2}{2}+\binom{2k-1}{2}=4k^2+2.
\]
Each even-degree monomial is a product of $k$ quadratic monomials,
so it lifts on this chart to a product of $k$ projective coordinates.
For the second group, factor off one of $a,b,c$ from the odd-degree
monomial. Lift its product with $w$ by the corresponding entry of
$\tau^{-1}P$, and lift the remaining factors by $k-2$ coordinates.
These are homogeneous forms of degree $k$ over $K((\tau))$.
Although their expressions involve $\tau^{-1}$, their expansions
in \eqref{eq:auxiliary} are regular in $\tau$ and have the stated
reductions.

By \eqref{eq:binarybound} the jet matrix of these forms modulo
$\{\nu_{1,t}\ge k\sqrt{8t}\}$ has full column rank at $\tau=0$.
A maximal minor thus stays nonzero over $K((\tau))$.
Since $4k^2+2$ is precisely the Hilbert function of three quadrics
in degree $k$, Lemma~\ref{intminor} transfers this rank to
characteristic zero. Intersecting the open conditions over $k$
proves the proposition.
\end{proof}

\smallskip\noindent\emph{Reading off the one-point constants.}
In Propositions~\ref{sixnew} and \ref{eightnew} set $t=1$.
At this slope the valuation is ordinary multiplicity, independent
of the parameters. For $D=6,8$ the two proofs give
$\ord_p s<k\sqrt D$ for every nonzero section of $kH$ on the
very general complex surface. Since $\Pic(X)=\Z H$ by
Noether--Lefschetz \cite[Expos\'e~XIX, Th\'eor\'eme~1.2]{SGA},
each integral curve $C$ through $p$ is cut out by such a section
for some $k\ge1$. Hence
\[
     \frac{H\cdot C}{\mult_p C}
          =\frac{kD}{\mult_p C}>\sqrt D.
\]
The volume upper bound gives equality for the infimum, with
no computing curve. This part of Theorem~\ref{main} is independent
of the collision argument.

\subsection{The endpoints and additional equations}
We return to characteristic zero. Two projected del Pezzo surfaces
give the bounds needed at and above the remaining endpoints.
Let $S$ be a del Pezzo surface of degree $e=1$ or $2$, with $H=-K_S$.
Take a smooth $B\in|H|$ and $P\in B$ such that $H|_B(-eP)$
is not torsion. In parameters $(u,v)$ with $B=(v=0)$,
\begin{equation}\label{unique}
 \{s\in H^0(S,mH):\nu_{1,e}(s)\ge me\}=\CC s_B^m.
\end{equation}
In fact restriction to $B$ vanishes, by the choice of $P$, and division
by $s_B$ reduces $m$ by one. A very general point of a fixed smooth
$B$ satisfies the non-torsion condition. We shall choose $B$ so that
the section on the right of \eqref{unique} does not descend.

\begin{proposition}\label{special}
We have $\str(2,2,2)=[1,\infty)\cap\QQ$ and, for each $b\ge2$,
\[
 \str(3,3)=\str(2,2,2,b)=[1,\infty)\cap\QQ .
\]
\end{proposition}
\begin{proof}
\emph{Two cubics.}
On a very general degree-one del Pezzo surface
$w^2=z^3+f_4(x,y)z+g_6(x,y)$ use the five sections of $3H$
\[
 [A:B:C:U:W]=[x^3:x^2y:y^3:xz:w].
\]
They have no common zero and the resulting finite map is an
isomorphism onto its image on $x\ne0$, as the ratios
$\frac yx,\frac{z}{x^2},\frac{w}{x^3}$ are recovered there.
The image satisfies
\[
 B^3=A^2C,\qquad AW^2=U^3+UQ_2(A,B,C)+Q_3(A,B,C),
\]
where $Q_2$ represents $x^2f_4$ and $Q_3$ represents $x^3g_6$.
Indeed the sums of two elements of $\{0,1,3\}$ include $0,\ldots,4$,
and the sums of three include $0,\ldots,6$.
These equations cut out a complete intersection since the first is
irreducible and the second does not vanish identically on it.
The image has degree $(3H)^2=9$, hence is the entire intersection
scheme-theoretically by unmixedness.
For $t>1$ take a strict jet on $S$ in the isomorphism locus and
apply Lemma~\ref{spec}.

For $t=1$ choose a general smooth anticanonical member
$B_0=(\lambda x+\mu y=0)$ with $\lambda\mu\ne0$.
Choose $P$ as in \eqref{unique}, away from $x=0$.
In degree $k$ the only possible pullback attaining equality
is a multiple of $(\lambda x+\mu y)^{3k}$.
It cannot be a polynomial in the five displayed generators.
Indeed take $y=1$, $w=0$, and consider the three local branches
$z=z_j(x)$ through the distinct roots of
$z^3+f_4(0,1)z+g_6(0,1)=0$. The roots are simple for general
coefficients. At $x=0$ the generators have the same values on
all branches, and their derivatives form the vector
$(0,0,0,z_j(0),0)$. The three derivatives of a polynomial in them
are therefore a fixed scalar times $z_j(0)$, whereas the proposed
power has the same nonzero derivative $3k\lambda\mu^{3k-1}$
on each branch. All sections on the image are induced by polynomials,
so the assertion follows.

\smallskip\noindent\emph{Three quadrics.}
Write a very general degree-two del Pezzo surface as
$w^2=g_4(x,y,z)$. Choose the line $z=0$ transverse to the branch
curve. We can arrange that $g_4(x,y,0)$ is even in $x$ and $y$.
Indeed the involution of the line interchanging the two members of
each of two pairs of branch points exists by invariance of the cross
ratio under a double transposition. Put its fixed points at zero
and infinity, so the four roots occur in opposite pairs.
Consider the six sections of $2H$
\[
 [A:B:C:U:V:W]=[x^2:y^2:z^2:xz:yz:w].
\]
The map is finite and an isomorphism onto its image on $z\ne0$.
Every quartic monomial divisible by $z$ is a product of two of
the five displayed conics. Hence $g_4$ is represented by a quadratic
form $G(A,B,C,U,V)$, and the equations are
\[
 U^2=AC,\qquad V^2=BC,\qquad W^2=G(A,B,C,U,V).
\]
They are successively monic in $U,V,W$ over $\CC[A,B,C]$.
The intersection has degree eight and equals the image, as before.
For $t<2$ use Proposition~\ref{eightnew}.
For $t>2$ the result follows from the del Pezzo bound.
For $t=2$ take a general line $\lambda x+\mu y+\eta z=0$ with
$\lambda\mu\ne0$, and use its smooth inverse image as $B$ in
\eqref{unique}, with $P$ off $z=0$. The only candidate in degree $k$
is $(\lambda x+\mu y+\eta z)^{2k}$. On $z=0$ every polynomial in
the six generators is invariant under $(x,y,w)\mapsto(-x,y,w)$.
The candidate is not, by its $x^{2k-1}y$ term. This proves strictness
also at the endpoint.

\smallskip\noindent\emph{An additional equation.}
Since $R_b(t)\ge1$, \eqref{down} now applies for every $t\ge1$.
\end{proof}

\begin{proposition}\label{small}
For every multidegree of general type the strict range of the very
general complete intersection contains all integers from $1$ to $7$.
For types $(2,3)$ and $(2,2,2)$ it contains every integer $r\ge1$.
In every case it contains $[2,3]\cap\QQ$. More precisely, for the
two low-degree systems indicated below we have, at rational slopes,
\[
 \str(2,3)\supset[1,5]\cup[6,\infty),\qquad
 \str(2,2,3)\supset[1,10]\cup[12,\infty).
\]
\end{proposition}
\begin{proof}
An interval $[1,7]$ in the strict range persists on adjoining
any degree $2\le b\le5$ by \eqref{down}, since $1\le R_b(t)\le5$
on it. Degrees at least six have already been treated.

\smallskip\noindent\emph{A quartic or a quintic equation.}
The hypersurface cases follow from Proposition~\ref{hypval}.
For at least two equations choose a largest degree $d\in\{4,5\}$
and any other degree $b\le d$. We prove $[1,7]\subset\str(d,b)$.
In \eqref{up}, $N=\binom{b+3}{3}-1-\mathbf{1}_{\{b=d\}}$, which is at
least $b^2$.
For $d=4$ the only possible failure of \eqref{down} at any slope
is $t=b$. Then $bt=b^2$ and \eqref{up} works. Thus a quartic
together with a further equation gives all rational slopes $t\ge1$.

For $d=5$, the intervals to check are
$\frac{5}{4}< R_b(t)<\frac{9}{5}$ and $\frac{22}{5}<R_b(t)<5$.
The second requires $b=5$ and $1<t<\frac{25}{22}$, so $5<bt<N$.
For the first interval, the two possible ranges of $bt$ lie in
\[
 \left[\frac{5b^2}{9},\frac{4b^2}{5}\right]
 \quad\text{and}\quad
 \left[\frac{5b^2}{4},\frac{9b^2}{5}\right].
\]
For $b=2$ these lie respectively in $(\frac{9}{5},\frac{22}{5}]$ and $[5,9]$.
For $b=3,4,5$ both lie in $[5,N]$, since $N=19,34,54$ respectively.
Thus \eqref{up} proves the claim.

\smallskip\noindent\emph{Quadrics and cubics.}
For type $(2,3)$, apply \eqref{up} on a cubic surface with $b=2$
and $N=9$ to get $(\frac{3}{2},\frac{9}{2}]$. On a quadric take $b=3$ and $N=15$
to get $(\frac{8}{3},5]$. For $t>6$ use \eqref{down} on the cubic,
and for $t=6$ use Proposition~\ref{critical} since $h^0(H)=5$.
The slope $\frac{3}{2}$ follows from Lemma~\ref{cyclicendpoint} with
$(H^2,a,b)=(3,1,2)$ on the cubic. Proposition~\ref{sixnew}
gives all smaller slopes down to one.
Type $(2,2,2)$ is covered by Proposition~\ref{special}.

Two cubics or three quadrics together with a further equation
give every rational slope at least one by Proposition~\ref{special} and \eqref{down}.
For type $(2,2,3)$ start from a degree-four del Pezzo
surface $(2,2)$ and take $b=3$. Then $N=24$ and \eqref{up} gives
$(\frac{4}{3},8]$. Lemma~\ref{cyclicendpoint} with $(H^2,a,b)=(4,1,3)$
adds $\frac{4}{3}$. For $1\le t<\frac{4}{3}$ use \eqref{down} on $(2,3)$
with $b=2$, since $\frac{3}{2}<\frac{2}{t}\le2$. For $8<t\le10$ or $t\ge12$,
use \eqref{down} on $(2,3)$ with $b=2$ once more, since $\frac{t}{2}$
is in the range just proved. This also proves the assertion on
$[2,3]$ in every case.
The list exhausts the multisets of twos and
threes with $\sum_i(d_i-1)\ge4$.
\end{proof}

\subsection{Prescribing the branch curve in a nodal pencil}

The freedom to choose the marked jet in Theorem~\ref{nodal}
can sometimes be reduced. The next lemma produces a jet lying
on a curve of a prescribed degree even when the full space of
jets has more parameters than the linear system.

\begin{lemma}\label{ratio}
Take $(S,A)=(\PP^2,\OO(1))$ or
$(\PP^1\times\PP^1,\OO(1,1))$. Put $H=aA=-K_S$,
$D_0=H^2$, and choose $b>a$. Write
\[
 d_-=(b-a)A\cdot H,\qquad d_+=bA\cdot H .
\]
For a rational $t\ge1$ suppose $bt>D_0$. Set
$\alpha_0=\sqrt{D_0bt}-D_0$.
If nonnegative integers $i,j$ with $m=i+j$ satisfy
\begin{equation}\label{eq:ratiorange}
 m-D_0\left(1-\frac{i}{d_-}\right)<\alpha_0
 \le m-D_0\frac{j}{d_+},
\end{equation}
then $t$ is in the strict range after adjoining an
equation of degree $b$ to $S$.
\end{lemma}

\begin{proof}
Fix the degree $k$ to be tested upstairs. On the base we will
apply the proof of Theorem~\ref{nodal} with $M=bkA$ and slope
$bt$. Use the nodal member provided in Proposition~\ref{input}.
Here we may prescribe the integer $m$ in Lemma~\ref{nodal:rows}.
Choose a rational $\alpha$ sufficiently close to $\alpha_0$ from
below so that, with $w=(m-\alpha)/D_0$,
\[
            \frac{j}{d_+}<w<1-\frac{i}{d_-},
            \qquad wd_-,wd_+\notin\Z.
\]
This is possible also at the right endpoint of
\eqref{eq:ratiorange}. Use the cycle, the component of relative
position $w$, and its coordinate $v$ as in the proof of
Theorem~\ref{nodal}. Denote the component by $C_*$.
The generic curve $B$ has genus one.

For $l=b-a$ or $b$, write $d=lA\cdot H$. The space
$V=H^0(B,lA|_B)$ has dimension $d$ by Riemann--Roch, and
all its elements lift to $S_L$ since $H^1(S,(l-a)A)=0$.
By \eqref{nodal:support} the reductions of sections regular at
the generic point of $C_*$ are supported in
$[-wd,(1-w)d]$. They fill the span of the $d$ monomials in that
interval. To see this, the module of sections of $V$ of order
at least zero along $C_*$ is a full $R$-lattice.
It contains a rescaled basis. It is bounded because taking the
first $d+1$ Taylor coefficients at the lifted point of $B$ is
injective on $V$, and these coefficients belong to $R$ on the
module. Indeed the sections are regular near the chosen smooth
point of $C_*$, as in the nodal proof. The kernel of reduction
is the lattice multiplied by $s$. Thus the image has dimension
$d$, as claimed.

Choose lifts $L_-\in H^0(S_L,(b-a)A)$ and
$G_+\in H^0(S_L,bA)$ whose restrictions reduce to $v^i$ and
$v^{-j}$, respectively, in compatible local frames.
Both are units near the chosen point on the generic curve.
If $z$ denotes the equation of $B$, take the branch
\[
             F=zL_- -\tau G_+,\qquad
             z=\tau U\,\frac{G_+}{L_-}.
\]
The second equation determines $z$ formally in $\tau,v-1,U-1$
over $L$ since its left side minus its right side has
$z$-derivative one at $\tau=0$. At $U=v=1$ the point is on
the branch, and $F=\tau G_+(U-1)$. Thus over $L((\tau))$
the branch is smooth there, and $F$ can replace $U-1$ as the
high-weight parameter.

After division of a column at level $h$ by $\tau^h$, its
reduction at $\tau=0$ is
$U^h((G_+/L_-)|_B)^h g(v)$. The ratio on $B$ is a unit near the
marked section of the model and reduces to $v^{-m}$. Consequently
the subsequent reduction in $s$ is exactly the one in
Theorem~\ref{nodal}. The row argument proves jet injectivity on
the base in degree $bk$ with threshold
$(H\cdot bkA)\sqrt{bt/D_0}=bk\sqrt{bA^2t}$.
The restriction of weights $(1,t)$ on the cover defined by
$\xi^b=F$ is $(1,bt)$. Apply the norm to a degree-$k$ section
as in Lemma~\ref{cyc}. The base degree $bk$ is all that is needed.
The nonvanishing of the resulting jet minor over the extension
field suffices by Lemma~\ref{intminor}.
\end{proof}

\begin{corollary}\label{extraranges}
For rational slopes we have the following inclusions.
\[
 \left(\frac{22}{5},\frac{5476}{1125}\right]\subset\str(5),
 \qquad
 \left(5,\frac{1225}{216}\right]\subset\str(2,3).
\]
\end{corollary}
\begin{proof}
Here are the substitutions in \eqref{eq:ratiorange}.
\[
\renewcommand{\arraystretch}{1.4}\begin{array}{c|ccc|cc|c}
 S & b & d_- & d_+ & i & j & \text{interval for }\alpha_0\\ \hline
 \PP^2 & 5&6&15&4&4&(5,\frac{28}{5}]\\
 \PP^2 & 5&6&15&5&2&(\frac{11}{2},\frac{29}{5}]\\
 \PP^1\times\PP^1 &3&4&12&3&1&(2,\frac{10}{3}]\\
 \PP^1\times\PP^1 &3&4&12&3&2&(3,\frac{11}{3}]
\end{array}
\]
In the first pair $\alpha_0=\sqrt{45t}-9$. In the second
$\alpha_0=\sqrt{24t}-8$. In each pair the intervals overlap.
\end{proof}

\section{From weighted order to strict inequalities}\label{sec:collision}

We allow successive collisions in either coordinate direction. For
the general technique of specializing monomial schemes see
Evain \cite{Evain}.

A rectangle of side lengths $(a,b)$ will stand for the valuation
$\nu_{a,b}$. A cut divides one rectangle into two by a segment
parallel to one of its sides and joining the two opposite sides.
We allow any finite sequence of such cuts, each made in just one of
the rectangles already obtained.

\begin{proposition}[Successive collisions]\label{collision}
Let $X$ be a smooth integral projective surface, $H$ an ample line
bundle and $D=H^2$. Suppose that in parameters at some point of $X$
and for some $A,B>0$ we have
\[
 \nu_{A,B}(s)< k\sqrt{DAB}
 \qquad(k\ge1,\quad 0\ne s\in H^0(X,kH)).
\]
Cut the rectangle $(A,B)$ into rectangles $(a_i,b_i)$,
$1\le i\le r$. At very general distinct points $p_i$ with very general
formal parameters, let $\nu^{(i)}_{a_i,b_i}$ denote the corresponding
valuations. Then
\begin{equation}\label{cutbound}
 \sum_{i=1}^r \nu^{(i)}_{a_i,b_i}(s)
 < k\sqrt{D\sum_{i=1}^r a_i b_i}=k\sqrt{DAB}
 \qquad(0\ne s\in H^0(X,kH)).
\end{equation}
The supremum of the left side divided by $k$ is $\sqrt{DAB}$.
For a fixed $r$ the points and parameters work simultaneously for
all real side lengths and all cuts satisfying the hypotheses.
\end{proposition}

\begin{proof}
Write $I(a,b;m)=\{f:\nu_{a,b}(f)\ge m\}$ in the local parameters
under consideration. Fix $k$ and thresholds $m_i\ge0$ with
$\sum_i m_i\ge k\sqrt{DAB}$. Assign to each intermediate rectangle
the sum of the thresholds of the final rectangles inside it.
We require injectivity of evaluation of $H^0(X,kH)$ on the disjoint
union of the schemes defined by the current ideals $I(a,b;m)$.
Before the first cut this is precisely the vanishing supplied by
the hypothesis. We show that one cut preserves injectivity for
a suitable choice of the two new points and parameters.

Consider a cut of $(a,b)$ into $(a,b_1)$ and $(a,b_2)$, with
$b=b_1+b_2$ and $m=m'_1+m'_2$. The other direction follows by
interchanging the two parameters. Take analytic coordinates $(u,v)$
at the point being replaced, in a neighborhood disjoint from the other
points. This is possible even for given formal parameters, since
the ideal at the point is determined by a finite jet. With distinct
constants $c_1,c_2$, put
\[
 h_{\ell j}=\max\left\{0,\left\lceil
       \frac{m'_\ell-b_\ell j}{a}\right\rceil\right\},\qquad
 P_j(u,\tau)=\prod_{\ell=1}^2(u-c_\ell\tau)^{h_{\ell j}}.
\]
Consider $\mathcal J=(v^jP_j(u,\tau):j\ge0)$.
Since $P_{j+1}$ divides $P_j$ and $P_j=1$ for large $j$, the quotient
is the finite direct sum, over $j$, of the modules
$v^j\CC[\tau,u]/(P_j)$. Each is free over $\CC[\tau]$ by monic
division. The same statement holds for analytic germs by Weierstrass
division. For $\tau\ne0$ the two factors are relatively prime, so the
fiber imposes exactly the two required conditions in parameters
$(u-c_\ell\tau,v)$ at $(c_\ell\tau,0)$.
At $\tau=0$ each generator has weight
\[
 a(h_{1j}+h_{2j})+bj\ge m'_1+m'_2=m .
\]
Thus $\mathcal J_0\subset I(a,b;m)$. Evaluation on the special
fiber remains injective, since vanishing there imposes at least
the old condition. Including the unchanged summands at all other
points, evaluation is a map to a locally free module over the
parameter disc. A nonzero maximal minor at zero stays nonzero for
small $\tau$. Fix such a nonzero $\tau$ before making the next cut.
This inductive choice only requires finitely many steps, and the
coordinate neighborhoods can be shrunk at each step.

For the resulting tuple of monomial ideals, injectivity is Zariski
open in the points and finite jets of the parameters. Indeed, each
ideal contains a power of the maximal ideal, and substitution of
truncated parameters with invertible linear part is algebraic.
The preceding argument proves that this open set is nonempty.
There are only countably many tuples of monomial ideals of finite
colength, including the unit ideal, even as all side lengths and
thresholds vary. For each $k$ and each tuple occurring in this
argument retain its nonempty open set. The spaces of finite jets
over the configuration space are irreducible, with smooth surjective
transition maps. As in Lemma~\ref{continuity} we may therefore choose
one very general configuration and compatible formal parameters in
all these open sets. A violation of \eqref{cutbound} would give an
excluded tuple by taking $m_i=\nu^{(i)}_{a_i,b_i}(s)$.

To see sharpness, fix the side lengths and choose $0<\delta<1$.
For the thresholds
\[
 m_i=(1-\delta)k a_i b_i\sqrt{\frac{D}{AB}}
\]
the sum of the colengths is
\[
 \sum_i\frac{m_i^2}{2a_i b_i}+O(k)
 =(1-\delta)^2\frac{Dk^2}{2}+O(k)<h^0(X,kH)
\]
for large $k$. Some nonzero section satisfies all the conditions,
and $\sum_i m_i=(1-\delta)k\sqrt{DAB}$. Let $\delta$ tend to zero.
\end{proof}

Cutting $(1,T)$ into strips $(1,t_i)$ with $\sum_i t_i=T$ gives
\eqref{sum} whenever the one-point bound holds at slope $T$.
In particular, if $r\in\str(X,H)$, the $r$ unit squares in $(1,r)$
give $\sum_i\ord_{p_i}s<k\sqrt{Dr}$.

\begin{corollary}[Squares of unequal sizes]\label{squares}
Assume the hypotheses of Proposition~\ref{collision} and suppose
$\Pic(X)=\Z H$. If the final rectangles are squares of side lengths
$\lambda_1,\ldots,\lambda_r$, put $Q=\sum_i\lambda_i^2=AB$.
For very general points and every integral curve $C$ on $X$ one has
\begin{equation}\label{weightedcurve}
 H\cdot C>\sqrt{\frac{D}{Q}}\sum_i\lambda_i\mult_{p_i}C .
\end{equation}
The coefficient is optimal. On the blow-up of the indicated points
the class $\pi^*H-\sqrt{\frac{D}{Q}}\sum_i\lambda_i E_i$ is strictly nef
and has square zero.
\end{corollary}
\begin{proof}
Write $C\in|kH|$ and take its defining section in \eqref{cutbound}.
Each valuation is $\lambda_i$ times ordinary order, so the parameters
drop out. Multiplication by $\sqrt{\frac{D}{Q}}$ gives \eqref{weightedcurve}.
The stated class has positive intersection with every strict
transform and with every exceptional curve. Its square is zero.
Increasing the coefficient would give a class of negative square,
which cannot be nef.
\end{proof}

\begin{remark}\label{fibsquares}
The rectangle $(2,4)$ admits a cut into two squares of side two.
Keeping one and dividing the other into four unit squares gives
the weights $(2,1,1,1,1)$ at five points. More generally, let
$f_1=f_2=1$ and $f_{j+2}=f_{j+1}+f_j$. For $n\ge4$ take
\[
 (A,B)=(f_{n-1},\,2f_{n-1}+f_{n-2}).
\]
After removing two squares of side $f_{n-1}$, the remaining
rectangle has sides $f_{n-1},f_{n-2}$. Removing a largest square
at each step is the Euclidean algorithm, and gives in all $n$
squares, with side lengths
\begin{equation}\label{fibweights}
 (f_{n-1},f_{n-1},f_{n-2},\ldots,f_2,f_1).
\end{equation}
The ratio $\frac{B}{A}$ lies strictly between two and three.
Thus it suffices to know the one-point strict bound for rational
slopes in $[2,3]$ to obtain all these examples.
\end{remark}

\subsection{Consequences for fixed and varying surfaces}
\begin{proof}[Proof of Theorem~\ref{fixedintro} and the fixed-surface
case of Theorem~\ref{real}]
First take any $T\ge D$. We claim that the estimate
\[
 \nu_{1,T}(G)<(H\cdot G)\sqrt{\frac{T}{D}}
\]
holds simultaneously for all nonzero effective divisors $G$.
For $T>D$ use Theorem~\ref{nodal} with $M=\OO_X(G)$.
Indeed $K_X$ is nef by adjunction, so Lemma~\ref{nodal:tangent}
provides the required nodal section. Also $h^1(X,\OO_X)=0$
by the Koszul resolution. This makes the list of line bundles
countable.

For $T=D$ we apply Theorem~\ref{fixed:endpoint}. A general hyperplane
section is smooth and connected and has positive genus by adjunction.
The Koszul resolution gives $h^0(X,H)=c+3\le D$. To see the inequality,
use $D\ge4$ for $c=1$, $D\ge6$ for $c=2$ and $D\ge2^c$ for $c\ge3$.

Now cut $(1,T)$ into strips $(1,t_i)$. For each line bundle $M$ of
positive $H$-degree, the injectivity part of Proposition~\ref{collision}
applies to $H^0(X,M)$ with threshold $(H\cdot M)\sqrt{\frac{T}{D}}$.
The proof uses only injectivity for the initial ideal, so the same
argument works for any finite system of sections with its given
threshold. Taking the countable intersection over $M$ and the lists
of monomial ideals gives \eqref{sumdiv}. For $M=kH$ we obtain
\eqref{sum}, and sharpness follows from the last paragraph of the
proof of Proposition~\ref{collision}. Taking $t_i=1$ gives
\eqref{ineq} for $r\ge D$. The resulting class is strictly nef of
square zero, proving Theorem~\ref{fixedintro}.
\end{proof}

\begin{proof}[Proof of the remaining case of Theorem~\ref{real}]
The strict range contains every rational slope at least one for
hypersurfaces of degree at least six by Proposition~\ref{hypval},
and for types $(3,3)$ and $(2,2,2)$ by Proposition~\ref{special}.
For quartics we have all slopes greater than one, and a further
equation of any degree $b\ge2$ gives the full range. Indeed
\eqref{down} works except at $t=b$, where \eqref{up} applies
since $h^0(X_4,bH)-1=2b^2+1$ by Riemann--Roch and Kodaira vanishing.
This property persists under adjoining further equations by
\eqref{down}. Lemma~\ref{continuity} supplies the real slopes
greater than one. For $0<T<1$, interchange the parameters and
multiply the valuation of slope $\frac{1}{T}$ by $T$.
Proposition~\ref{collision} gives \eqref{sum} and sharpness.
By Noether--Lefschetz \cite[Expos\'e~XIX, Th\'eor\`eme~1.2]{SGA},
$\Pic(X)=\Z H$. Applying \eqref{sum} to a defining section of
$G\in|kH|$ gives \eqref{sumdiv}.
\end{proof}

\begin{remark}
For the plane with $H=\OO(1)$, Theorem~\ref{nodal} applied with
a nodal cubic as polarization and Proposition~\ref{collision}
give $\sum_i\nu_i(F)<\deg(F)\sqrt T$ for every nonconstant
homogeneous form $F$ at very general jets whenever $T>9$.
The condition is on the total slope. Taking every $t_i=1$
recovers the strict plane inequality at more than nine points.
\end{remark}

\subsection{Replacement by a plane configuration}\label{sub:replace}
For a positive unit vector $w=(w_1,\ldots,w_s)$, write
$\mathcal P_X(w)$ for the assertion
\begin{equation}\label{normalized}
 \sum_i w_i\ord_{p_i}F< k\sqrt D
 \qquad(0\ne F\in H^0(X,kH),\ k\ge1)
\end{equation}
at very general points. In its weak version we allow equality.
We use $H=\OO(1)$ on the plane. The following form of the product
argument of Ro\'e and Ross \cite{RR} records where strictness enters.

\begin{lemma}[Replacement]\label{groups}
Suppose $\mathcal P_X(w)$ holds and the weak version of
$\mathcal P_{\PP^2}(z)$ holds for a positive unit vector $z$ of length
$h$. Then
\[
 \mathcal P_X(w_1z_1,\ldots,w_1z_h,w_2,\ldots,w_s)
 \quad\text{holds}.
\]
For $s=1$ the conclusion is also strict if the assertion on $X$
is weak and that on the plane is strict.
\end{lemma}
\begin{proof}
Fix $k$ and nonnegative integral multiplicities with
\[
 w_1\sum_{j=1}^h z_jm_{1j}+\sum_{i=2}^s w_i m_i\ \ge\ k\sqrt D .
\]
If the corresponding incidence dominates the configuration space,
closedness gives a nonzero section at every distinct configuration.
Fix centers $p_i$ satisfying the asserted bound on $X$. Replace
$p_1$ in a coordinate chart by $\tau(a_j,b_j)$, with the $(a_j,b_j)$
chosen to satisfy the plane bound. The evaluation matrix is
holomorphic in $\tau$ and has nonzero kernel over the field of
meromorphic germs. Clearing poles and common powers of $\tau$ gives
a holomorphic family $F_\tau$ with $F_0\ne0$ satisfying the
prescribed conditions for small $\tau\ne0$.

Let $G_N(u,v,\tau)$ be the initial homogeneous part of this family
in a trivialization at $p_1$. Then $N\le\ord_{p_1}F_0$.
Substitute $(u,v)=\tau(U,V)$, divide by $\tau^N$ and specialize.
The nonzero polynomial $G_N(U,V,1)$ has degree at most $N$ and
orders at least $m_{1j}$ at the respective points. Hence
\[
 \ord_{p_1}F_0\ge N\ge \sum_j z_jm_{1j}.
\]
The other orders persist at zero, contradicting \eqref{normalized}.
In the last case of the lemma the sum is positive, so the polynomial
is nonconstant and the plane inequality is strict. This again gives
a contradiction. There are only countably many lists of integral
multiplicities and degrees, independently of the real weights.
\end{proof}

For $h$ equal weights $\frac{1}{\sqrt h}$ on the plane, the weak bound holds
for $h=4,9$, and the strict bound holds for $h>9$ by the plane example
above. For four points use a general conic through them. For nine
points use the smooth cubic through them, subtracting every copy of
that cubic first. Each copy contributes equally to the two sides.

\begin{proof}[Proof of Theorem~\ref{main}]
For general type, Propositions~\ref{small} and \ref{collision}
give \eqref{normalized} for equal weights at $1\le r\le7$.
Replace each of two centers by four points for $r=8$, and a
single center by $r$ points for $r\ge9$, using Lemma~\ref{groups}.
For the K3 types every integer $r\ge1$ other than the quartic
exception is covered by
Propositions~\ref{hypval}, \ref{small} and \ref{collision}.

By the Noether--Lefschetz theorem for complete intersections
\cite[Expos\'e~XIX, Th\'eor\`eme~1.2]{SGA}, $\Pic(X)=\Z H$.
An integral curve $C$ thus belongs to $|kH|$ for some $k\ge1$.
For its defining section \eqref{normalized} gives
$\sum_i\mult_{p_i}C<k\sqrt{Dr}$. Since $H\cdot C=kD$,
this is \eqref{ineq}. The boundary class has positive intersection
with every strict transform and with each exceptional curve.
Its square is zero, proving maximality.
\end{proof}

\begin{proof}[Proof of Corollary~\ref{hyp}]
Only $(d,r)=(4,1)$ remains. Since $\Pic(X)=\Z H$, the tangent
plane section $B$ at a very general point $p$ is integral.
It has an ordinary node at $p$ by Lemma~\ref{nodal:tangent},
since the tangent hyperplane is unique at each point of a
hypersurface.
Thus $H\cdot B=4=2\mult_p B$.
For every other integral curve $C$ through $p$,
$H\cdot C=B\cdot C\ge2\mult_p C$ by local intersection multiplicity.
\end{proof}

\section{Exposed and non-exposed rays}\label{cones}

We identify curve and divisor classes on a smooth surface by the
intersection pairing. A face is exposed if a supporting hyperplane
cuts out that face. The distinction between using all the points
and omitting just one point will be important. Compare the use of
isotropic nef classes in \cite[Sections~2 and~3]{LU}.

Let $Y$ be the blow-up of $r$ distinct points on $X$. For
$\varnothing\ne I\subseteq\{1,\ldots,r\}$ and positive weights
$w=(w_i)_{i\in I}$ with $\sum_{i\in I}w_i^2=1$, set
\[
 F(w)=\pi^*H-\sqrt D\sum_{i\in I}w_i E_i .
\]
We call $I$ the support of this weight vector, regarding it as a
vector of length $r$ with zero entries off $I$.

\begin{lemma}\label{facecriterion}
Suppose that $F(w)$ on the blow-up of the points in $I$ alone is
strictly nef. On $Y$ one has
\begin{equation}\label{face}
 \NE(Y)\cap F(w)^\perp
 =\RR_{\ge0}F(w)+\sum_{j\notin I}\RR_{\ge0}E_j .
\end{equation}
This is a simplicial face. Its ray spanned by $F(w)$ is extremal,
and is exposed exactly when $I$ is the full set of indices. In fact
every proper subface of \eqref{face} containing that ray is
non-exposed.
\end{lemma}

\begin{proof}
Write $F=F(w)$. It is nef, $F^2=0$, and its only orthogonal
integral curves are the exceptional curves over the unused points.
To pass from curves to their closed cone, take an ample class $A$.
The slice $A\cdot Z=1$ of $\NE(Y)$ is compact by Kleiman's
criterion. It is the convex hull of the closure of the normalized
integral curve classes $\frac{[C]}{A\cdot C}$, since the convex hull of a
compact set in finite dimension is compact. Any limit of pairwise
distinct such classes is nef. Indeed, each fixed integral curve
has nonnegative intersection with all but at most one of them.
By the Hodge index theorem a nef limit orthogonal to $F$ is a
nonnegative multiple of $F$. A convex combination orthogonal to
$F$ uses only orthogonal terms. This gives one inclusion in
\eqref{face}. The other follows because a nef class is a limit of
ample classes and is therefore pseudoeffective.

The displayed generators are independent. Every supporting
hyperplane through $F$ is defined by a nonzero nef class orthogonal
to $F$. The index theorem makes this class proportional to $F$
itself. Thus \eqref{face} is the only proper exposed face containing
the ray, which proves all the assertions.
\end{proof}

\begin{theorem}\label{faces}
Let $X$ be a very general smooth complete intersection surface of
general type or K3 type, and blow up $r\ge2$ very general points.
For $w_i=\frac{1}{\sqrt{|I|}}$ on $I$, the conclusions of
Lemma~\ref{facecriterion} hold for every nonempty $I$.
In particular $\NE(Y)$ has at least $2^r-2$ non-exposed
extremal rays.
\end{theorem}

\begin{proof}
Except for a singleton on a quartic the claim follows at once from
Theorem~\ref{main} and Lemma~\ref{facecriterion}. Distinct subsets
give distinct rays. In the exceptional case let $B$ be the strict
transform of the tangent plane section on the one-point blow-up.
Its class is $H-2E_i$. We show that its normal bundle is non-torsion
at a very general pointed quartic.
Let $T$ be the normalization
of a nodal plane quartic and $a,b$ the two points above the node.
By adjunction $\OO_T(1)=K_T(a+b)$.
The exceptional divisor cuts out $a+b$ on $B\simeq T$, whence
$\OO_B(B)=\OO_T(1)(-2a-2b)=K_T(-a-b)$. Conversely, for a smooth curve $T$ of genus
two and general $a,b$, the degree-four series $|K_T+a+b|$ is
base point free of dimension two. It identifies $a,b$ and is
birational since a double cover of a conic would give $2K_T$, excluded
by $a+b\not\sim K_T$. The genus formula then forces precisely one
ordinary node. Since $\operatorname{Sym}^2T\to\Pic^2(T)$ is
surjective, $K_T(-a-b)$ is non-torsion for very general $a,b$.
To realize this quartic as a tangent section, extend its equation
$G_4$ to $G_4+wG_3=0$ in $\PP^3$, with $G_3$ general and nonzero
at the node. Bertini gives smoothness off the plane, and smoothness
on it follows directly. In the irreducible family of pointed smooth
quartics with nodal tangent section, blowing up the marked point
gives a smooth family of strict transforms. Triviality of any fixed
positive power of their degree-zero normal bundles is closed by
semicontinuity and proper by the preceding example.

The restriction sequences give $h^0(mB)=1$ for every $m\ge1$.
On the one-point blow-up the Picard group is $\Z H\oplus\Z E_i$.
An integral curve orthogonal to $B$ must therefore be linearly
equivalent to a positive multiple of $B$, so it equals $B$.
The other points avoid this curve. Hence the only additional
orthogonal curve on $Y$ has class $F(w)$ itself, and the slice
argument of Lemma~\ref{facecriterion} is unchanged.
\end{proof}

\begin{corollary}\label{polyhedral}
For every type in Theorem~\ref{main}, the nef cone of the blow-up of
a very general member at $r$ very general points is polyhedral over
$\RR$ if and only if $r\le1$.
\end{corollary}
\begin{proof}
For $r\le1$ the Picard number is at most two. For $r\ge2$ use the
equal weights on the full set of points. The corresponding $F$ spans
an extremal ray of $\NE(Y)$ whose dual face in the nef cone is also
a ray, by the index theorem. In a full-dimensional pointed polyhedral
cone in dimension $r+1$, the face dual to an extremal ray has
dimension $r$, a contradiction. This proof includes the two-point
blow-ups of the K3 surfaces of degrees six and eight.
\end{proof}

\subsection{Unequal weights and an eight-dimensional family}

\begin{corollary}\label{fibfaces}
For every type in Theorem~\ref{main}, $\NE(Y)$ has at least
$\frac{r!}{4}$ exposed extremal rays of the form $F(w)$ if $r\ge4$,
and at least $\frac{r!}{4}$ non-exposed ones if $r\ge5$.
\end{corollary}
\begin{proof}
Use \eqref{fibweights} with $n=r$ and then with $n=r-1$, appending
a zero in the latter case. Normalize to Euclidean norm one.
Propositions~\ref{hypval} and \ref{small} supply the required slope
in $(2,3)$. By Corollary~\ref{squares} the classes on the support
are strictly nef. Apply Lemma~\ref{facecriterion}.
There are two pairs of equal entries and all other entries are
distinct. Permuting the entries gives the stated count.
\end{proof}

The next construction uses a known sphere of plane classes to vary
the weights on a fixed blow-up of $X$. Put
\[
 \Sigma=\left\{z\in\RR_{>0}^{10}:
         \sum_j z_j=3,\ \sum_j z_j^2=1\right\}.
\]
This is the positive part of an eight-sphere in its affine span.
For instance $(\frac{3}{5},\frac{4}{15},\ldots,\frac{4}{15})$ belongs to $\Sigma$.

\begin{lemma}\label{planesphere}
The weak form of $\mathcal P_{\PP^2}(z)$ holds for every $z\in\Sigma$.
It is strict outside a countable union of proper hyperplane
sections of $\Sigma$.
\end{lemma}
\begin{proof}
On the plane blown up at ten very general points, the class
$L-\sum z_jE_j$, with $L$ the pullback of a line, is isotropic
and orthogonal to the canonical class. It is nef by the ten-point
theorem of de Fernex \cite{deF}, in the form
of \cite[Proposition~8]{CMR}. One can pass from integral to real
classes by density of rational points on the sphere, using
stereographic projection from the displayed rational point and
closedness of the nef cone.

For a plane curve of degree $d>0$ with multiplicities $m_j$,
the equation $\sum z_jm_j=d$ cuts a proper hyperplane section
unless all $m_j=m$ and $d=3m$. The latter is impossible, since
$10m>3m\sqrt{10}$ contradicts the plane bound at ten points.
The remaining hyperplanes form a countable family.
\end{proof}

\begin{theorem}\label{continuum}
Let $X$ and $Y$ be as in Theorem~\ref{faces}. Then $\NE(Y)$ has a continuum of exposed extremal
rays for $r\ge10$ and a continuum of non-exposed extremal rays
for $r\ge11$.
\end{theorem}
\begin{proof}
Fix $10\le n\le r$ and set $s=n-9$. On the first $n$ points
use the normalized weights
\[
 w(z)=\frac{1}{\sqrt s}\bigl(z_1,\ldots,z_{10},
                     \underbrace{1,\ldots,1}_{s-1}\bigr).
\]
They have norm one. The equal-weight bound at $s$ centers is
strict by Theorem~\ref{main}, except for a quartic with $s=1$,
where Corollary~\ref{hyp} gives the weak bound. Use
Lemma~\ref{groups} to replace the first center by ten points.
By Lemma~\ref{planesphere}, $\mathcal P_X(w(z))$ holds for all
$z\in\Sigma$ in the strict case and outside the indicated countable
union in the quartic exception. The remaining set has full measure
in $\Sigma$ and cardinality continuum.

Since $\Pic(X)=\Z H$, each class $F(w(z))$ is strictly nef on the
blow-up of the first $n$ points. They give distinct rays since the
coefficient of $\pi^*H$ is fixed. Lemma~\ref{facecriterion} gives
exposed rays for $n=r$ and non-exposed ones for $n=r-1$.
\end{proof}

\begin{remark}[Ordinary points and real slopes]
Theorem~\ref{main} and Corollary~\ref{hyp} determine the equal-weight
constant for every positive number of very general points on the
very general complete intersections considered here.
For a single weighted valuation, the ranges above leave open, in
particular, the intervals $(\frac54,\frac95)$ and
$(\frac{5476}{1125},5)$ on a quintic, and
$(\frac{1225}{216},6)$ on a surface of type
$(2,3)$. These intervals contain no integer. The absence of an
interval from a sufficient range makes no assertion of failure.
\end{remark}

\section*{AI disclosure}
OpenAI's ChatGPT was used in developing the mathematical arguments,
including the degeneration, collision, covering and characteristic-two arguments,
and in drafting and revising the manuscript.

\end{document}